\documentclass{siamltex}
\usepackage{amssymb}
\usepackage{bm} 
\usepackage{graphicx}
\usepackage{graphics}
\usepackage{color}
\usepackage[normalem]{ulem}
\usepackage{caption2}
\usepackage{psfrag}
\usepackage{amsmath}
\usepackage{amscd}
\usepackage{amsfonts}
\usepackage{float}
\usepackage{placeins}
\usepackage{algorithm}
\usepackage{latexsym}
\usepackage{lscape}
\usepackage{arydshln}
\usepackage{multirow}
\usepackage{booktabs}
\providecommand{\bv}{\boldsymbol{v}}
\providecommand{\bU}{\boldsymbol{U}}
\providecommand{\bF}{\boldsymbol{F}}
\providecommand{\bC}{\boldsymbol{C}}
\providecommand{\td}{\text{d}}
\providecommand{\la}{\langle}
\providecommand{\ra}{\rangle}
\providecommand{\nolinenumbers}{}
\providecommand{\email}[1]{\texttt{#1}}
\makeatletter
\@ifundefined{theorem}{\newtheorem{theorem}{Theorem}[section]}{}
\@ifundefined{lemma}{}{}
\@ifundefined{proof}{}{}
\makeatother
\makeatletter
\@ifundefined{diag}{}{}
\makeatother
\begin{document}
\title{A Landscape Method for Reconstructing Diffraction Gratings at a Single Wavenumber and Incidence Angle\thanks{This work was partially supported by the National Natural Science Foundation of China
(Grant Nos. 12225102, T2321001, 12288101, 12301555 and 12622126)
and the Natural Science Foundation of Shandong Province (Grant No. ZR2025QB01).}}

%\nolinenumbers

%Authors: full names plus addresses.
\author{Zhihao Sheng\thanks{School of Mathematics, Shandong University, Jinan 250100, China (\email{shengzh\_98@163.com}, \email{xzheng@sdu.edu.cn}).}
\and Lei Zhang\thanks{School of Mathematical Sciences,
 Beijing International Center for Mathematical Research,
 Center for Quantitative Biology, Center for Machine Learning Research,
 Peking University, Beijing 100871, China (\email{zhangl@math.pku.edu.cn}).}
\and Qiuyu Zheng\thanks{School of Mathematics, Jilin University, Changchun 130012, China\newline(\email{zhengqy1023@mails.jlu.edu.cn}).}
\and Xiangcheng Zheng\footnotemark[2]}
\maketitle

% 摘要
\begin{abstract}
The inverse diffraction grating problem is a classical inverse problem with wide scientific and engineering applications. However, how to produce an accurate reconstruction of the grating profile under data at a single frequency and a single incident angle, with less dependence on good initial guesses, remains a challenging issue. Furthermore, how to evaluate the impact of different parameters on the structure and  complexity of the inverse diffraction grating problem receives limited attentions in the literature.
In this work, we propose a landscape algorithm for the inverse diffraction grating problem. The algorithm systematically locates multiple stationary points  by the functional high-index saddle dynamics. An appropriate reconstructed profile can then be selected from a collection of candidate minimizers. 
Compared with most existing solvers, the landscape method relies only on the observed data at a single wavenumber and a single incident angle. Furthermore,
a comparison with a benchmark solver shows that the landscape method identifies an accurate reconstruction that is not recovered by the multi-start gradient descent method under the tested settings.
Several numerical experiments are presented,
which not only illustrate the effectiveness of the landscape method on profile reconstruction, but provide a comprehensive investigation for the reliability of the objective values and the impacts of noise, Tikhonov regularization, and incident angle on the reconstruction from the perspective of the landscape.
\end{abstract}

% 关键词
\begin{keywords}
inverse diffraction grating, saddle point, saddle dynamics, solution landscape 
\end{keywords}

% % MSC codes
 \begin{AMS}
78A46, 65N30
 \end{AMS}

% 引言
%%%%%%%%%%%%%%%%%%%%%%%%%%%%%%%%%%%%%%%%%%%%%%%%%%%%%%%
%%%%%%%%%%%%%%%%%%%%%%%%%%%%%%%%%%%%%%%%%%%%%%%%%%%%%%%
\section{Introduction}

% 写作目的：从反散射背景引出反光栅问题，并严格区分正问题适定性与反问题的唯一性和稳定性。
Inverse scattering problems seek to determine an unknown scatterer from measured wave fields,
and arise in radar and sonar,
geophysical exploration,
nondestructive testing,
medical imaging,
and optical imaging \cite{HayesM2009JOE,MoreiraA2013GRSM,ParkY2018NP,PastorinoM2004Measurement}.
Among them,
inverse diffraction grating problems determine periodic profiles from measured wave fields and are important in diffractive optics \cite{BaoG2012JOSAA,BaoG2022Springer,NiuT2024IP,XuX2023SIAM}.
Compared with the direct diffraction grating problem under the prescribed grating profile, which is well-posed under appropriate assumptions with well-developed numerical methods  \cite{ChenZ2003SINUM,JiangX2022IMAJNA,ZhangR2022SINUM}, the inverse diffraction grating problem aims to recover the unknown profile from wave field data and is generally nonlinear and ill-posed.
There exist several theoretical studies for the inverse diffraction grating problem %depend on the admissible profiles, material properties, incident fields, and measurement configurations 
\cite{BaoG2015IP,HettlichF1997IP,KirschA1994IP,NiuT2026SIIMS}, and
numerical reconstruction from  data also attracts extensive attentions.

% 写作目的：概括现有反演方法，引出单频、单角度、不需要好初值猜测反演方法的目的驱动。
Basically, the numerical methods for the inverse diffraction grating problem include nonlinear optimization-based iterative methods and imaging-based direct methods.
Iterative approaches include regularized Levenberg--Marquardt and Halley iterations requiring a carefully chosen initial guess \cite{HettlichF2002IP},
two-step algorithms \cite{BrucknerG2003IP}, 
and joint optimization of the density and profile \cite{BrucknerG2003PIA}.
The finite-element-based methods have been developed in \cite{RathsfeldA2004SIAM,ZhangR2015JCP} to recover periodic material distributions and grating profiles using measurements at multiple incident angles or multiple frequencies.
Regularization,
including early stopping,
can improve stability with respect to measurement errors \cite{ItoK2015WS,TikhonovA1977Wiley}.
Other approaches combine high-order perturbation with conjugate gradient optimization using energy data at one frequency or jointly at multiple frequencies \cite{ItoK1999IP},
and operator expansions with constrained quadratic optimization \cite{MalcolmA2014WM}.
Furthermore, an iterative boundary integral method reconstructs small perturbations using a flat initial profile \cite{ZhengJ2017IP}.
On the other hand, direct methods include factorization and linear sampling,
with some formulations using near-field data from point sources at multiple positions \cite{ArensT2003IP,HuG2012MMAS}.
Explicit inversion formulas have also been derived for small perturbations of dielectric interfaces \cite{BaoG2014SIIMS}.
When measurements at several frequencies are available,
the multifrequency continuation method is a classical strategy that
allows progressively finer features to be recovered \cite{BaoG2013JOSAA,ChenY1997IP}.

Despite significant progresses in numerical methods for the inverse diffraction grating problem, most methods depend on data at multiple frequencies or multiple incident angles,
or on good initial guesses to produce appropriate reconstructed profiles. Indeed, how to produce an appropriate reconstruction from limited data is a challenging issue in both theory and computation \cite{Col,HettlichF2002IP}. Furthermore, how to evaluate the impact of different parameters on the structure and its complexity of the inverse diffraction grating problem is rarely considered in the literature due to the lack of appropriate tools.
%This naturally raises the question of how to obtain a reliable grating reconstruction with less requirements on data and initial guesses. 
In recent years, the concept of solution landscape has been developed in \cite{YinJ2021SCM}, which contains stationary points of the complex systems and their connections to
provide a macroscopic view of the solution space, cf. \cite{WuS2026PRL,YinJ2020PRL,ZhangX2026CS} for its wide applications.
A main advantage of the solution landscape approach lies in the employment of the information of high-index saddle points to locate multiple local minimizers by high-index saddle dynamics (HiSD) \cite{YinJ2019SISC}, which thus reduces the dependence on good initial guesses. This naturally inspires us to follow the idea of the solution landscape method for reconstruction based on the observed data.

Motivated by the above discussions, we  investigate the inverse diffraction grating problem with profile recovery from data by the landscape method in this work. The main contributions are summarized as follows:
\begin{itemize}
\item \textbf{A landscape algorithm based on functional HiSD (FHiSD).}
Following the FHiSD framework in \cite{DuN2026FHiSD} for non-convex optimal control problems,
we formulate the FHiSD for the inverse diffraction grating problem to identify multiple stationary points of the objective functional.
With a Fourier parametrization,
we derive the corresponding Fourier coefficient dynamics and develop their numerical implementation.
We then develop the landscape algorithm to construct a pathway map consisting of stationary points and their connections,
using only the data at a single wavenumber and a single incident angle.
The algorithm employs information of high-index saddle points to systematically locate multiple local minimizers through downward searches \cite{YinJ2021SCM},
thereby providing a collection of candidates for comparison.
Numerical experiments  demonstrate the effectiveness of the landscape algorithm and  suggest its less dependence on initial guesses  than the benchmark solver used in this paper.

\item \textbf{Analysis of inverse diffraction grating landscape.} 
\begin{itemize}
\item \textit{Reliability of objective values.} 
The inverse diffraction grating landscapes reveal that,
at low wavenumbers,
the lowest objective values may be nearly equal despite markedly different corresponding grating profiles and reconstruction errors.
The objective value alone may therefore be insufficient to identify the profile closer to the exact grating.
In contrast measurements at a higher wavenumber may help to distinguish competing reconstruction candidates.
Furthermore, when objective values alone are insufficient to distinguish these candidates,
a combination of physical constraints and the examination of objective values can lead to a more accurate reconstruction.

\item \textit{Effects of noise and regularization.} 
The inverse diffraction grating landscapes reveal how noise and Tikhonov regularization affect the structure of the solution space.
Specifically, an appropriate Tikhonov regularization could simplify the landscape and reduce the effect of noise.
Furthermore, at lower noise levels,
the regularization can simplify the structure of the solution space with little effect on reconstruction accuracy, which provides  some justification for the  application of  regularization.
In contrast, at large noise levels,
a relatively large regularization parameter may degrade reconstruction accuracy,
indicating that it is not always appropriate to impose strong regularization.

\item \textit{Effects of incident angle.}
We examine the impact of the incident angle on grating reconstruction, based on profiles with different complexities.
Numerical results suggest that for a given profile, the  data under different incident angles may lead to reconstructions with different accuracies, and there may exist a specific incident angle that corresponds to a simple landscape and a good reconstruction. 
These results suggest that the incident angle should be carefully selected for single-angle measurements.

\end{itemize}
\end{itemize}

The remainder of this paper is organized as follows.
Section \ref{sec2} formulates the inverse diffraction grating problem and summarizes the derivative formulas used in the FHiSD.
Section \ref{sec3} develops the FHiSD and its numerical implementation.
Section \ref{sec4} develops the landscape algorithm and performs numerical experiments and comparisons to test its effectiveness.
Section \ref{sec5} examines the reliability of objective values,
the role of physical constraints,
and the effects of noise,
Tikhonov regularization,
and the incident angle.
Some concluding remarks are addressed in the last section.

%%%%%%%%%%%%%%%%%%%%%%%%%%%%%%%%%%%%%%%%%%%%%%%%%%%%%%%
%%%%%%%%%%%%%%%%%%%%%%%%%%%%%%%%%%%%%%%%%%%%%%%%%%%%%%%
\section{Inverse diffraction grating problem}\label{sec2}

This section formulates the inverse diffraction grating problem and presents the derivative formulas required by the FHiSD.

\subsection{Problem formulation}

\begin{figure}[h]
\centering
\includegraphics[width=0.75\textwidth]{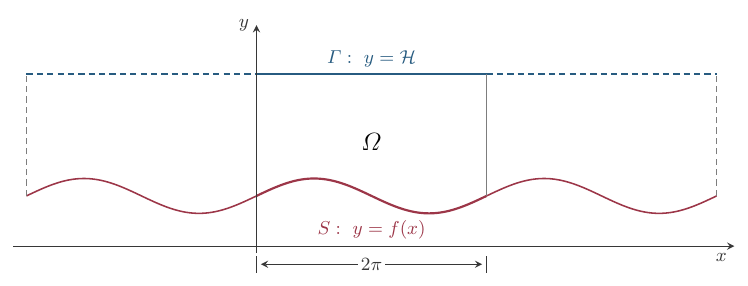}
\caption{Geometry of the direct diffraction grating problem.}
\label{fig:direct-scattering-grating}
\end{figure}

We consider the scattering of a time harmonic plane wave by a perfectly conducting periodic grating  (cf. \cite{BaoG2022Springer} and the references therein), where the grating profile is a $2\pi$-periodic function $y=f(x)$ shown in Figure \ref{fig:direct-scattering-grating}.
The grating surface in one period is $S:=\{(x,f(x)):0<x<2\pi\}$.
At the fixed measurement height $\mathcal H$,
the artificial transparent boundary is $\varGamma=\{(x,y)\in\mathbb R^2:y=\mathcal H,\ 0<x<2\pi\}$.
The scattering problem is formulated within the domain $\varOmega=\{(x,y)\in\mathbb R^2:f(x)<y<\mathcal H,\ 0<x<2\pi\}$.

For a wavenumber $\kappa>0$ and an incidence angle $\theta\in(-\pi/2,\pi/2)$,
consider a plane wave incident on the grating from above.
Under transverse electric polarization,
the incident field is $u^{\text{inc}}=e^{{\rm i}(\alpha x-\beta y)}$,
where $\alpha=\kappa\sin\theta$ and $\beta=\kappa\cos\theta$.
The incident field $u^{\text{inc}}$ and the scattered field generated by the grating together form the total field $u$,
which satisfies the quasi-periodic condition
\begin{align}\label{idg:eq:quasi-periodicity}
u(0,y)=u(2\pi,y)e^{-2\pi{\rm i}\alpha}.
\end{align}
Let $H_{\rm qp}^1(\varOmega)$ denote the subspace of $H^1(\varOmega)$ consisting of functions satisfying \eqref{idg:eq:quasi-periodicity} in the trace sense on the lateral boundaries.
The total field $u\in H_{\rm qp}^1(\varOmega)$ is the unique weak solution of the boundary value problem
\begin{align}\label{DP}
\left\{\begin{aligned}
    &\varDelta u + \kappa^2 u = 0, && (x,y)\in\varOmega, \\
    &u = 0, && (x,y)\in S, \\
    &\partial_2 u = T u + g, && (x,y)\in\varGamma,
\end{aligned}\right.
\end{align}
where the boundary source term is given by $g = -2{\rm i}\beta e^{{\rm i}(\alpha x-\beta \mathcal H)}$.
The Dirichlet-to-Neumann (DtN) operator $T$ is defined as
\begin{align*}
    Tu = \sum\limits_{n\in\mathbb{Z}}{\rm i}\beta_n u_n(\mathcal H)e^{{\rm i}\alpha_n x},~u_n(\mathcal H):=\frac{1}{2\pi}\int_{0}^{2\pi}u(x,\mathcal H)e^{-{\rm i}\alpha_n x}\td x,
\end{align*}
where $\alpha_n = \alpha + n$, $\beta_n^2 = \kappa^2 - \alpha_n^2$ and $\beta_n$ is chosen such that $\operatorname{Re}\beta_n\geqslant 0$ and $\operatorname{Im}\beta_n\geqslant 0$. 
The notation $\partial_i$ denotes the differentiation with respect to the $i$th variable of $(x,y)$ for $i=1,2$ throughout this paper. 

The inverse diffraction grating problem aims to reconstruct the profile $f(x)$ from the total field data measured on $\varGamma$.
Following \cite{BaoG2013JOSAA,BaoG2022Springer},
the admissible set is defined by
\begin{align*}
\mathcal A:=\Big\{f\in C_{\rm per}^2([0,2\pi]):\max_{x\in[0,2\pi]}f(x)<\mathcal H\Big\},
\end{align*}
where $C_{\rm per}^2([0,2\pi])$ denotes the space of $2\pi$-periodic $C^2$ functions.
Let $U\in L^2(\varGamma)$ denote the measured total field on $\varGamma$.
For each $f\in\mathcal A$,
let $u\in H_{\rm qp}^1(\varOmega)$ be the unique weak solution of \eqref{DP}.
With the scattering operator $F:\mathcal A\to L^2(\varGamma)$ defined by $F(f):=u|_{\varGamma}$,
the inverse diffraction grating problem is formulated as the minimization problem
\begin{align}\label{OF}
\min_{f\in\mathcal A}J(f):=\frac12\|F(f)-U\|^2_{L^2(\varGamma)}
=\frac12\int_{\varGamma}|F(f)-U|^2\td s.
\end{align}

\subsection{Derivatives of scattering operator and objective
functional}
\begingroup
\emergencystretch=2em
This subsection summarizes the first- and second-order derivative formulas for the scattering operator and the objective functional.
For $f\in\mathcal A$,
let $\varOmega_f$ denote the domain $\varOmega$ corresponding to the profile $f$.
By \cite[Theorem 5.11]{BaoG2022Springer},
the first-order Fr\'echet derivative of $F$ is characterized as follows.
\par
\endgroup
\begin{theorem}%[First order derivative of the scattering operator]
\label{thm:first-shape-derivative}
{Let $f\in\mathcal A$ and $\eta\in C_{\rm per}^2([0,2\pi])$.}
Then the Fr\'echet derivative of $F$ at $f$ in the direction $\eta$ is
$
F'(f)[\eta]=u_\eta'|_\varGamma,
$
where $u_\eta'\in H_{\rm qp}^1(\varOmega_f)$ is the unique weak solution of the boundary value problem
\begin{align}\label{linearized-full}
\left\{\begin{aligned}
&\varDelta u_\eta'+\kappa^2u_\eta'=0,
&& (x,y)\in{\varOmega_f},\\
&u_\eta'(x,f(x))
   =-\eta(x)\partial_2 u(x,f(x)), && x\in(0,2\pi),\\
&\partial_2 u_\eta'=Tu_\eta', && (x,y)\in\varGamma.
\end{aligned}\right.
\end{align}
%The field $u_\eta'$ satisfies the quasi-periodic condition \eqref{idg:eq:quasi-periodicity}.
\end{theorem}

By an argument similar to that used to prove Theorem~3.5 in \cite{HettlichF2002IP},
we obtain the following result.

\begin{theorem}
\label{thm:second-shape-derivative}
Let $f\in\mathcal A$.
Then $F$ is twice continuously Fr\'echet differentiable on a neighborhood of $f$
in $C_{\rm per}^2([0,2\pi])$.
If $f''$ is Lipschitz continuous,
then for any $\eta,\xi\in C_{\rm per}^2([0,2\pi])$,
\begin{align*}%\label{second-forward-derivative}
F''(f)[\eta,\xi]=u_{\eta,\xi}''|_{\varGamma},
\end{align*}
where $u_{\eta,\xi}''\in H_{\rm qp}^1({\varOmega_f})$ is the unique weak solution of
\begin{align*}%\label{second-linearized-full}
\left\{\begin{aligned}
&\varDelta u_{\eta,\xi}''+\kappa^2u_{\eta,\xi}''=0,
&& (x,y)\in{\varOmega_f},\\
&u_{\eta,\xi}''(x,f(x))=b_{\eta,\xi}(x),
&& x\in(0,2\pi),\\
&\partial_2u_{\eta,\xi}''=Tu_{\eta,\xi}'',
&& (x,y)\in\varGamma.
\end{aligned}\right.
\end{align*}
Here the boundary data is given by
\begin{align*}%\label{second-shape-boundary}
b_{\eta,\xi}(x)
:={}&-\eta(x)\partial_2u_\xi'(x,f(x))
-\xi(x)\partial_2u_\eta'(x,f(x))
\nonumber\\
&-\eta(x)\xi(x)\partial_{22}u(x,f(x)),
\end{align*}
where $u_\eta'$ and $u_\xi'$ solve \eqref{linearized-full}
in the directions $\eta$ and $\xi$, respectively.
\end{theorem}

In the formulas below, we denote
$\la w,z\ra_{L^2(\varGamma)}
:=\operatorname{Re}\int_{\varGamma}w\overline z\,\td s$
for $w,z\in L^2(\varGamma)$.
{For $f\in\mathcal A$ and $\eta,\xi\in C_{\rm per}^2([0,2\pi])$,
the first and second variations of $J$ are}
\begin{align}
J'(f)[\eta]
&=\la F(f)-U,F'(f)[\eta]\ra_{L^2(\varGamma)},\label{idg:eq:first-variation}\\
J''(f)[\eta,\xi]
&=\la F'(f)[\eta],F'(f)[\xi]\ra_{L^2(\varGamma)}
 +\la F(f)-U,F''(f)[\eta,\xi]\ra_{L^2(\varGamma)}.\notag
\end{align}
We incorporate these expressions with Theorems \ref{thm:first-shape-derivative}--\ref{thm:second-shape-derivative} to get
\begin{align*}
J'(f)[\eta]
=&\operatorname{Re}\int_{\varGamma}
\big(u-U\big)\overline{u_\eta'}\td s\\
J''(f)[\eta,\xi]
=&{}\operatorname{Re}\int_{\varGamma}
u_\eta'\overline{u_\xi'}\td s
+\operatorname{Re}\int_{\varGamma}
\big(u-U\big)
\overline{u_{\eta,\xi}''}\td s.
\end{align*}

%%%%%%%%%%%%%%%%%%%%%%%%%%%%%%%%%%%%%%%%%%%%%%%%%%%%%%%
%%%%%%%%%%%%%%%%%%%%%%%%%%%%%%%%%%%%%%%%%%%%%%%%%%%%%%%
\section{FHiSD for inverse diffraction grating}\label{sec3}
\begingroup
\emergencystretch=1em
% The high-index optimization-based shrinking dimer (HiOSD) method in \cite{YinJ2019SISC} provides a numerical approach for locating high-index saddle points. Building on this method, \cite{YinJ2021SCM} combines the generalized high-index saddle dynamics (GHiSD) with the downward and upward search algorithms to construct solution landscapes. 
Since the objective functional in \eqref{OF} may not be convex, there could exist several saddle points and local minimizers. To locate these stationary points and thus to propose the landscape algorithm later, we present the FHiSD for the inverse diffraction grating objective functional \eqref{OF} and develop a numerical method in Fourier coefficient space.
\par
\endgroup

\subsection{FHiSD formulation}
A profile $f^*\in\mathcal A$ is a stationary point of $J$ if $J'(f^*)=0$.
Its Morse index is the maximal dimension of a subspace of $C_{\rm per}^2([0,2\pi])$ on which $J''(f^*)$ is negative definite.
A stationary point of Morse index $k$ is called an index-$k$ saddle point of $J$.
In particular, a local minimizer is an index-$0$ saddle point.
Let $X=C_{\rm per}^2([0,2\pi];\mathbb R)$ and let $X^*$ denote its continuous dual.
In this subsection,
$\la\cdot,\cdot\ra$ denotes the duality pairing between $X^*$ and $X$.
For $f\in\mathcal A$ and $\eta,\xi\in X$,
the functionals $J'(f)$ and $J''(f)\eta$ belong to $X^*$ and satisfy
\begin{align*}
\la J'(f),\xi\ra=J'(f)[\xi],
\qquad
\la J''(f)\eta,\xi\ra=J''(f)[\eta,\xi].
\end{align*}
Following the FHiSD framework in \cite{DuN2026FHiSD}, the formal FHiSD for locating an index-$k$ saddle point of the inverse diffraction grating objective functional \eqref{OF} takes the following form
\begin{align}\label{idg:eq:fhisd}
\left\{
\begin{aligned}
\dot f
&=-J'(f)+2\sum_{i=1}^{k}\la J'(f),v_i\ra\,v_i,\\
\dot v_i
&=-J''(f)v_i+\la J''(f)v_i,v_i\ra\,v_i
+2\sum_{j=1}^{i-1}\la J''(f)v_i,v_j\ra\,v_j,
\quad 1\leqslant i\leqslant k.
\end{aligned}
\right.
\end{align}
Here $f=f(t)\in\mathcal A$ is the grating profile, $v_i=v_i(t)\in X$ for $1\leq i\leq k$ are directional variables, %$v_i=v_i(t)\in C_{\rm per}^2([0,2\pi])$,
and $k$ is the prescribed saddle index. We interpret the $X$-valued terms in \eqref{idg:eq:fhisd} as elements of $X^*$ via the embedding $\iota:X\to X^*$ induced by the $L^2(0,2\pi)$ inner product.
For notational simplicity, we omit $\iota$ in \eqref{idg:eq:fhisd}.
For example, $\dot f$ in the first equation represents the functional $\iota\dot f\in X^*$ defined by $\la\iota\dot f,\xi\ra=\int_0^{2\pi}\dot f(x)\xi(x)\td x$ for $\xi\in X$. The same interpretation applies to $\dot v_i$ and to the factors $v_i$ and $v_j$ outside the duality pairings.
The required functional evaluations follow from the first and second derivative formulas in \eqref{idg:eq:first-variation}.
The directional variables are taken to be orthonormal in $L^2(0,2\pi)$. We use \eqref{idg:eq:fhisd} only as motivation for the numerical method below.

%%%%%%%%%%%%%%%%%%%%%%%%%%%%%%%%%%%%%%%%%%%%%%%%%%%%%%%
%%%%%%%%%%%%%%%%%%%%%%%%%%%%%%%%%%%%%%%%%%%%%%%%%%%%%%%
\subsection{Fourier parametrization for grating profile}
To represent the grating profile by finitely many parameters,
we follow the parametrization introduced in Section 5.3 of \cite{BaoG2022Springer}.
Specifically,
the grating profile is approximated by a truncated Fourier series using the real basis functions $\phi_0(x)=1$,
$\phi_{2j-1}(x)=\cos(jx)$,
and $\phi_{2j}(x)=\sin(jx)$ for $1\leqslant j\leqslant N$.
The resulting approximation is
\begin{align}\label{finite-profile}
f_N(x)
&=\sum_{n=0}^{2N}c_n\phi_n(x)
=c_0+\sum_{n=1}^{N}
\left(c_{2n-1}\cos(nx)+c_{2n}\sin(nx)\right).
\end{align}
The Fourier coefficients are collected in the vector
$
\bC=(c_0,c_1,c_2,\ldots,c_{2N})^\top\in\mathbb R^{2N+1}.
$
{The condition $f_N\in\mathcal A$ restricts $\bC$ to the admissible coefficient set
$\mathcal C_N:=\{\bC\in\mathbb R^{2N+1}:f_N\in\mathcal A\}$.}
Set $\varOmega_N=\{(x,y):f_N(x)<y<\mathcal H,\ 0<x<2\pi\}$ and
$S_N=\{(x,f_N(x)):0<x<2\pi\}$.
For each $\bC\in\mathcal C_N$,
let $u_N\in H_{\rm qp}^1(\varOmega_N)$ be the unique weak solution of \eqref{DP} associated with $f_N$.
On the measurement boundary $\varGamma$, take the equally spaced points $(x_m,\mathcal H)$ with $x_m=2\pi m/M$, $0\leqslant m\leqslant M$.
Since $f_N$ is smooth and $\varGamma$ is fixed above the grating,
the scattering fields considered below have sufficient regularity on $\varGamma$ so that their pointwise values are well defined.
The values of $u_N$ at the measurement points define the discrete scattering operator
\begin{align*}
&\bF(\bC)
=\big(F_0(\bC),F_1(\bC),\ldots,F_M(\bC)\big)^\top\in\mathbb C^{M+1},
\end{align*}
where
$
F_m(\bC)
=\bigl(F(f_N)\bigr)(x_m,\mathcal H)
=u_N(x_m,\mathcal H),
\, 0\leqslant m\leqslant M.
$
The corresponding observation data are collected in the vector
$
\bU=(U_0,U_1,\ldots,U_M)^\top\in\mathbb C^{M+1},
$
where $U_m$ is the observed total field value at the measurement point $(x_m,\mathcal H)$.
{For the sampled observation data,
we define the discrete objective functional}
\begin{align}\label{finite-objective}
J_N(\bC)
=\frac12\|\bF(\bC)-\bU\|_2^2
=\frac12\sum_{m=0}^{M}|F_m(\bC)-U_m|^2.
\end{align}

The $L^2$ inner product on the profiles induces a weighted inner product on the coefficient space, represented by the Gram matrix of the Fourier basis in \eqref{finite-profile}. Since the stationarity condition $J_N'(\bC)=0$ is independent of the choice of inner product, we define the coefficient dynamics directly for $J_N$ using the standard Euclidean inner product. Thus, to compute $\nabla J_N$, it suffices to consider the partial derivatives of $J_N(\bC)$ with respect to $c_n$ for  $0\leq n\leq 2N$. For this purpose,
we differentiate $F_m(\bC)$  with respect to $c_n$ to get
\begin{align}\label{finite-derivative}
\frac{\partial F_m(\bC)}{\partial c_n}
=\left(F'(f_N)\left[\frac{\partial f_N}{\partial c_n}\right]\right)(x_m,\mathcal H)=\bigl(F'(f_N)[\phi_n]\bigr)(x_m,\mathcal H)
=u_n'(x_m,\mathcal H),
\end{align}
for $0\leqslant n\leqslant 2N$ and $0\leqslant m\leqslant M$,
where $u_n':=u_{\phi_n}'$.
Taking $\eta=\phi_n$ in Theorem \ref{thm:first-shape-derivative}, consistently with Theorem 5.15 of \cite{BaoG2022Springer},
we obtain that $u_n'\in H_{\rm qp}^1(\varOmega_N)$ is the unique weak solution of
\begin{align}\label{finite-first-problem}
\left\{
\begin{aligned}
&\varDelta u_n'+\kappa^2u_n'=0, && (x,y)\in\varOmega_N,\\
&u_n'(x,f_N(x))=-\phi_n(x)\partial_2u_N(x,f_N(x)),
&&x\in(0,2\pi),\\
&\partial_2u_n'=Tu_n', &&(x,y)\in\varGamma.
\end{aligned}
\right.
\end{align}
% The field $u_n'$ satisfies the quasi-periodic condition \eqref{idg:eq:quasi-periodicity}.
Based on above derivations, we further differentiate \eqref{finite-derivative} with respect to $c_p$ to get
\begin{align*}
\frac{\partial^2F_m(\bC)}{\partial c_n\partial c_p}
&\!=\!\Big(F''(f_N)\Big[\frac{\partial f_N}{\partial c_n},\frac{\partial f_N}{\partial c_p}\Big]\Big)(x_m,\mathcal H)\\
&=\bigl(F''(f_N)[\phi_n,\phi_p]\bigr)(x_m,\mathcal H)
=u_{n,p}''(x_m,\mathcal H),
\end{align*}
for $0\leqslant n,p\leqslant 2N$ and $0\leqslant m\leqslant M$,
where $u_{n,p}'':=u_{\phi_n,\phi_p}''$.
Taking $f=f_N$, $\eta=\phi_n$, and $\xi=\phi_p$ in Theorem \ref{thm:second-shape-derivative}
shows that $u_{n,p}''\in H_{\rm qp}^1(\varOmega_N)$ is the unique weak solution of
\begin{align}\label{finite-second-problem}
\left\{
\begin{aligned}
&\varDelta u_{n,p}''+\kappa^2u_{n,p}''=0,
&& (x,y)\in\varOmega_N,\\
&u_{n,p}''(x,f_N(x))=b_{n,p}(x),
&&x\in(0,2\pi),\\
&\partial_2u_{n,p}''=Tu_{n,p}'',
&&(x,y)\in\varGamma.
\end{aligned}
\right.
\end{align}
% The field $u_{n,p}''$ satisfies the quasi-periodic condition \eqref{idg:eq:quasi-periodicity}.
The boundary data are given by
\begin{align*}
b_{n,p}(x)
:={}&-\phi_n(x)\partial_2u_p'(x,f_N(x))
-\phi_p(x)\partial_2u_n'(x,f_N(x))\\
&-\phi_n(x)\phi_p(x)\partial_{22}u_N(x,f_N(x)).
\end{align*}

{Using \eqref{finite-objective} and \eqref{finite-derivative},
we obtain the gradient of $J_N$}
\begin{align}\label{idg:eq:discrete-gradient}
\nabla J_N(\bC)
=\left(
\frac{\partial J_N(\bC)}{\partial c_0},
\frac{\partial J_N(\bC)}{\partial c_1},
\ldots,
\frac{\partial J_N(\bC)}{\partial c_{2N}}
\right)^\top,
\end{align}
where
\begin{align*}
\frac{\partial J_N(\bC)}{\partial c_n}
=\operatorname{Re}\sum_{m=0}^{M}
u_n'(x_m,\mathcal H)\left(\overline{F_m(\bC)}-\overline{U_m}\right),
\qquad 0\leqslant n\leqslant 2N.
\end{align*}
{Differentiating the gradient components yields the Hessian}
\begin{align}\label{idg:eq:discrete-hessian}
H_N(\bC)
=\left(
\frac{\partial^2 J_N(\bC)}{\partial c_n\partial c_p}
\right)_{n,p=0}^{2N},
\end{align}
where
\begin{align*}
\frac{\partial^2 J_N(\bC)}{\partial c_n\partial c_p}
={}&\operatorname{Re}\sum_{m=0}^{M}
u_n'(x_m,\mathcal H)\overline{u_p'(x_m,\mathcal H)}\\
&+\operatorname{Re}\sum_{m=0}^{M}
\big(F_m(\bC)-U_m\big)\overline{u_{n,p}''(x_m,\mathcal H)},
\quad 0\leqslant n,p\leqslant 2N.
\end{align*}
Since $u_{n,p}''=u_{p,n}''$,
$H_N(\bC)$ is a real symmetric matrix.

Based on \eqref{idg:eq:discrete-gradient} and \eqref{idg:eq:discrete-hessian},
we define the coefficient dynamics by
\begin{align*}
\left\{
\begin{aligned}
\dot{\bC}
&=-\nabla J_N(\bC)
  +2\sum_{i=1}^{k}\la\nabla J_N(\bC),\bv_i\ra\bv_i,\\
\dot{\bv}_i
&=-H_N(\bC)\bv_i
  +\la H_N(\bC)\bv_i,\bv_i\ra\bv_i
  +2\sum_{j=1}^{i-1}\la H_N(\bC)\bv_i,\bv_j\ra\bv_j,
  \quad 1\leqslant i\leqslant k,
\end{aligned}
\right.
\end{align*}
where $\{\bv_i\}_{i=1}^k\subset\mathbb R^{2N+1}$ are orthonormal vectors 
and $\la\cdot,\cdot\ra$ and $\|\cdot\|$ denote the Euclidean inner product and norm on the coefficient space, respectively.

\subsection{{Numerical discretization}}
To solve the boundary value problems for the derivatives of $J_N$ numerically,
the finite element method is used.
For each $\bC\in\mathcal C_N$,
let $S_{N,h}$ be the polygonal boundary obtained by discretizing the grating profile $f_N$,
and let $\varOmega_{N,h}$ be the corresponding polygonal domain.
The domain $\varOmega_{N,h}$ is equipped with a regular triangulation of mesh size $h$ and matching nodes on the lateral boundaries.
Let $V_{h}$ be the space of continuous piecewise linear functions with complex values satisfying the quasi-periodic condition \eqref{idg:eq:quasi-periodicity} on this triangulation.
Set $V_{h,0}:=\{z_{h}\in V_{h}:z_{h}|_{S_{N,h}}=0\}$.
For a fixed $\bC$, we define
the sesquilinear form as
\begin{align*}
a_{N_T}(w,z)
:={}&\int_{\varOmega_{N,h}}
\left(
\nabla w\cdot\nabla\overline z
-\kappa^2w\overline z
\right)\td x\td y
-\left\langle T_{N_T}w,z\right\rangle_{\varGamma},
\end{align*}
for $w,z\in V_{h}$,
where $T_{N_T}$ is obtained by retaining the modes $|n|\leqslant N_T$ in $T$.
Here $\la\cdot,\cdot\ra_{\varGamma}$ denotes the sesquilinear duality pairing between $H_{\rm qp}^{-1/2}(\varGamma)$ and $H_{\rm qp}^{1/2}(\varGamma)$.
The finite element approximation $u_{h}\in V_{h,0}$ for the direct problem (\ref{DP}) associated with $f_N$ satisfies
\begin{align*}
a_{N_T}(u_{h},z_{h})
&=\left\langle g,z_{h}\right\rangle_{\varGamma},
\quad z_{h}\in V_{h,0}.
\end{align*}
Following the Dirichlet condition in \eqref{finite-first-problem},
the boundary values on $S_{N,h}$ are prescribed at the nodes by $u_{n,h}'=-\phi_n\partial_{2,h}u_h$,
where $\partial_{2,h}u_h$ denotes the nodal vertical derivative approximation computed from $u_h$.
With these prescribed boundary values,
the finite element approximation to $u_{n,h}'\in V_h$ satisfies
\begin{align*}
a_{N_T}(u_{n,h}',z_h)
&=0,
\quad z_h\in V_{h,0},\,\, 0\leqslant n\leqslant 2N.
\end{align*}
The values $u_h(x_m,\mathcal H)$ approximate $F_m(\bC)$,
and \eqref{finite-derivative} gives the corresponding approximations to its coefficient derivatives from $u_{n,h}'(x_m,\mathcal H)$.
These values are substituted into the component formula for \eqref{idg:eq:discrete-gradient} to evaluate $\nabla J_N(\bC)$.
Since solving the second derivative boundary value problems in \eqref{finite-second-problem} is computationally expensive,
the dimer method in \cite{YinJ2019SISC} gives the following approximation to the action of Hessian on $\bv$
\begin{align}\label{idg:eq:finite-hessian-vector}
H_N(\bC)\bv
\approx
\frac{\nabla J_N(\bC+\ell\bv)-\nabla J_N(\bC-\ell\bv)}{2\ell},
\end{align}
where $\ell>0$ is chosen such that
$\bC\pm\ell\bv\in\mathcal C_N$.
For simplicity,
the subscripts $h$ and $N_T$ are omitted below.

With $\nabla J_N(\bC)$ evaluated by the finite element procedure above and $H_N(\bC)\bv_i$ approximated by \eqref{idg:eq:finite-hessian-vector},
the coefficient dynamics are discretized in time as follows
\begin{align}\label{idg:eq:coefficient-hisd-discrete}
\left\{
\begin{aligned}
&\bC^{(r+1)}
=\bC^{(r)}
-\tau_r\Big[
\nabla J_N(\bC^{(r)})
-2\sum_{i=1}^{k}
\la\nabla J_N(\bC^{(r)}),\bv_i^{(r)}\ra\bv_i^{(r)}
\Big],\\
&\widehat{\bv}_i^{(r+1)}
=\bv_i^{(r)}
-\frac{\gamma_{i,r}}{2\ell}\Big[
\nabla J_N\big(\bC^{(r+1)}+\ell\bv_i^{(r)}\big)
\\
&\quad\quad\quad\quad
-\nabla J_N\big(\bC^{(r+1)}-\ell\bv_i^{(r)}\big)
\Big],
\quad\quad\quad 1\leqslant i\leqslant k,\\
&\big[\bv_1^{(r+1)},\ldots,\bv_k^{(r+1)}\big]
=\operatorname{orth}
\big[\widehat{\bv}_1^{(r+1)},\ldots,\widehat{\bv}_k^{(r+1)}\big].
\end{aligned}
\right.
\end{align}
Here $r=0,1,\ldots$ denotes the iteration number.
Following the numerical algorithms in \cite{YinJ2019SISC,YinJ2021SCM},
the directional vectors are orthonormalized and the variable step sizes $\tau_r$ and $\gamma_{i,r}$ may be chosen using the BB2 strategy.
Backtracking on $\tau_r$ ensures that $\bC^{(r+1)}\in\mathcal C_N$.
If either of the trial points $\bC^{(r+1)}\pm\ell\bv_i^{(r)}$ lies outside $\mathcal C_N$ for some $i$,
the perturbation length $\ell$ is reduced by backtracking as needed.

% The next section uses this numerical method to search for stationary points of different indices and construct the inverse diffraction grating landscape.

%%%%%%%%%%%%%%%%%%%%%%%%%%%%%%%%%%%%%%%%%%%%%%%%%%%%%%%
%%%%%%%%%%%%%%%%%%%%%%%%%%%%%%%%%%%%%%%%%%%%%%%%%%%%%%%
\section{Landscape algorithm for inverse diffraction grating}
\label{sec4}
Based on the FHiSD in Section \ref{sec3},
we develop a landscape algorithm for inverse diffraction grating problem.
The main idea follows from that of the solution landscape \cite{YinJ2021SCM}, 
 a pathway map consisting of stationary points and their connections. Specifically, 
starting from a high-index saddle point,
which may be obtained by the upward search proposed in \cite{YinJ2021SCM}, one can apply the FHiSD and follow the downward search method in \cite{YinJ2021SCM} to locate stationary points and local minimizers of the inverse diffraction grating problem for the construction of the landscape. Since the information of high-index saddle points has been involved, the landscape method not only reduces the dependence of the algorithm on good initial conditions to locate appropriate local minimizers, but also requires only the observed data at a single wavenumber and a single incident angle. 

The numerical settings below are used in all experiments unless otherwise specified.
For a prescribed noise level $\delta$,
the noisy observed data are given by
$
U_m^\delta=U_m(1+\delta\,{\rm rand}_m)$ for $0\leqslant m\leqslant M$,
where ``${\rm rand}_m$'' represents uniformly distributed random numbers in $[-1,1]$.
The $U_m$ denotes the total field at the measurement point $(x_m,\mathcal H)$ computed without added noise.
In numerical experiments,
the data vector $\bU$ in \eqref{finite-objective} is taken to be $\bU^\delta=(U_0^\delta,\ldots,U_M^\delta)^\top$.
%The same noisy data vector is used throughout each landscape construction.
For convenience,
the objective value at the point $\bC$ under consideration is denoted by
$
\widehat{J}:=J_N(\bC)$ in figures.
The exact profile is used to generate the data and to compute the following error after reconstruction
\begin{align}\label{idg:eq:reconstruction-error}
\mathrm{Err}(f_N)=\left(\frac1{2\pi}\int_0^{2\pi}|f_N(x)-f(x)|^2\td x\right)^{1/2}.
\end{align}
The incident angle is fixed at $\theta=-\pi/3$,
and the measurement height is $\mathcal H=2.1$.
For a grating profile $f$,
the computational domain is $\varOmega_f=\{(x,y):0<x<2\pi,\ f(x)<y<\mathcal H\}$.
During reconstruction,
the lower boundary is given by the candidate profile $f_N$.
The measurement boundary $\varGamma$ is divided into $M=80$ equal subintervals for data sampling.
The mesh is generated using the same uniform horizontal subdivision as the data sampling,
with an average vertical spacing not exceeding the horizontal spacing.
For each candidate profile,
the mesh is regenerated and $h$ is taken as the maximum element diameter.
The DtN truncation parameter is set to $N_T=10$.

% For the numerical FHiSD,
% the dimer length is fixed at $\ell=10^{-4}$,
% and the coefficient and directional step sizes are initialized at $\tau_0=\gamma_{i,0}=10^{-4}$.
% Let $\mathbf g^{(r)}$ denote the reflected negative gradient in the coefficient update,
% and let $\mathbf d_i^{(r)}$ denote the dimer approximation to $-H_N(\bC^{(r)})\bv_i^{(r)}$.
% The subsequent step sizes are updated using the BB2 strategy,
% with a separate step size for each direction.
% The BB2 candidate step sizes are
% \begin{align*}
% \tau_{r+1}
% &=\frac{|\langle\Delta\bC^{(r)},\Delta\mathbf g^{(r)}\rangle|}
% {\|\Delta\mathbf g^{(r)}\|^2},\quad
% \gamma_{i,r+1}
% =\frac{|\langle\Delta\bv_i^{(r)},\Delta\mathbf d_i^{(r)}\rangle|}
% {\|\Delta\mathbf d_i^{(r)}\|^2},
% \end{align*}
% where $\Delta\mathbf a^{(r)}=\mathbf a^{(r+1)}-\mathbf a^{(r)}$ for each quantity involved.
% If a trial coefficient update produces an inadmissible profile,
% the coefficient step size is reduced by backtracking.
% The computed stationary points are required to satisfy $\|\nabla J_N(\bC)\|<10^{-2}$.

For the numerical FHiSD,
the nominal dimer length is set to $\ell=10^{-4}$,
and the step sizes are initialized at $\tau_0=\gamma_{i,0}=10^{-4}$ and subsequently updated using the BB2 strategy.
If a trial coefficient update produces an inadmissible profile,
the coefficient step size is reduced by backtracking.
The computed stationary points are required to satisfy $\|\nabla J_N(\bC)\|<10^{-2}$.
Each FHiSD run is limited to $10^4$ iterations.
%For each downward search branch, the initial coefficient vector is taken to be $\bC_{\rm init}=\bC_*\pm0.5\,\bv_j$, where $\bC_*$ is the parent stationary point and $\bv_j$ is a selected normalized unstable direction.

\subsection{Grating reconstruction by the landscape method}
\begin{figure}[!bp]
\centering
\includegraphics[width=0.8\textwidth]{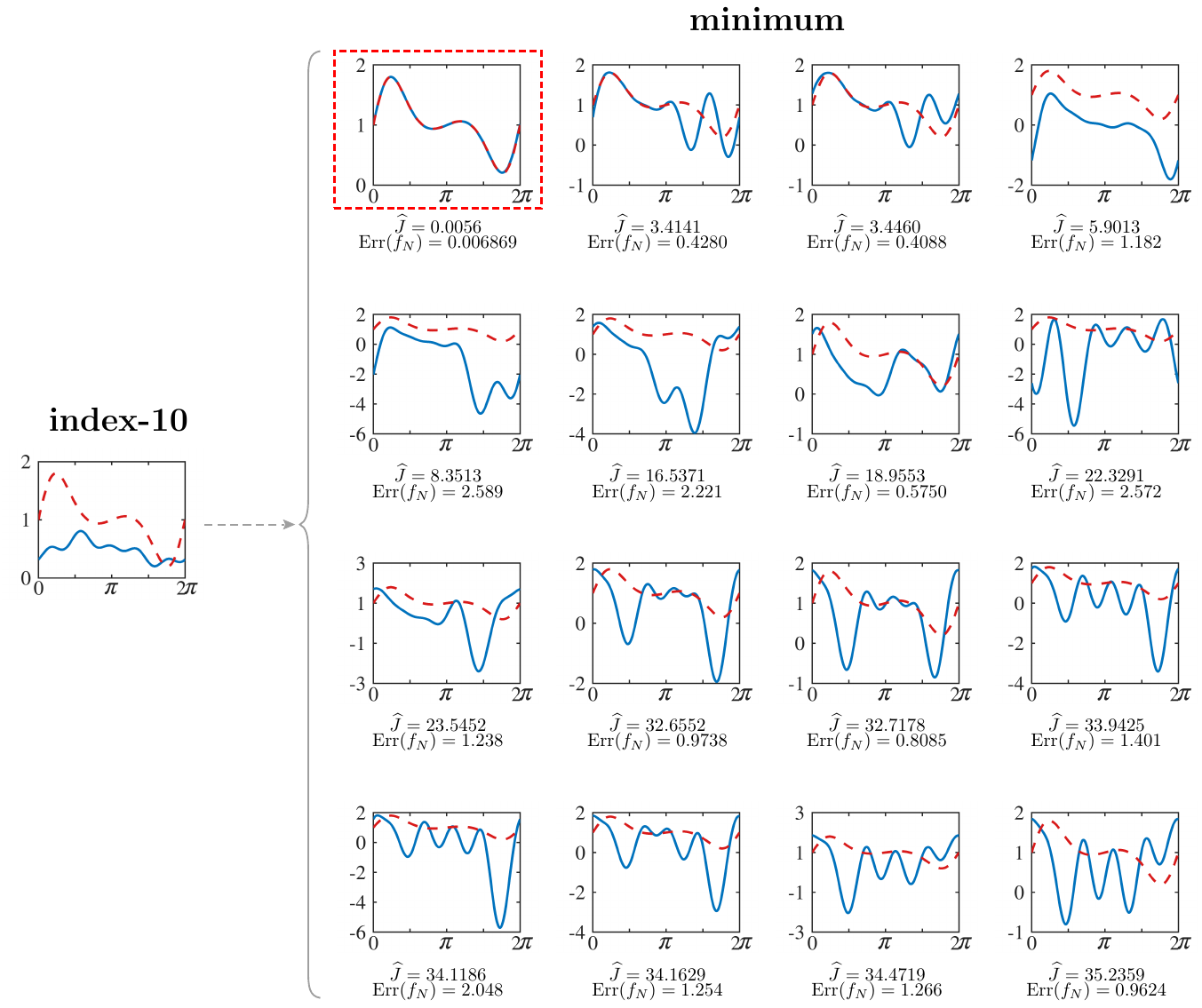}
\caption{Inverse diffraction grating landscape for profile~\eqref{example_Sec4} (exact profiles in dashed red, reconstructed profiles in solid blue).}
\label{fig:example1-landscape}
\end{figure}

To demonstrate the effectiveness of the landscape method,
we consider the asymmetric grating profile
\begin{align}\label{example_Sec4}
f(x)=1+0.8\sin\big(x+1.2\sin x\big),
\qquad x\in[0,2\pi].
\end{align}
The wavenumber is selected as $\kappa=5.5$,
the noise level is $\delta=0.02$,
and the truncation order is $N=5$
(such that $\bC\in\mathbb R^{11}$). Due to the space limitation, only a portion of the resulting inverse diffraction grating landscape  is shown in Figure \ref{fig:example1-landscape}, where
the red dashed curves represent the exact profile $f$
and blue solid curves represent the profiles $f_N$ determined by the corresponding stationary points. 
In all subsequent figures, the minimizer with the lowest objective value will be surrounded by a dashed box.
%The initial profile is taken to be $f_N^{(0)}(x)=0.6$,
%with coefficient vector $\bC^{(0)}=(0.6,0,\ldots,0)^\top$.
%The initial direction vectors are selected from the negative eigendirections of a symmetrized finite-difference approximation to $H_N(\bC^{(0)})$.
%With this initialization,
%the numerical FHiSD is applied to locate an index-$10$ saddle point.
%Downward searches are performed from this saddle point to locate index-$3$ saddle points,
%followed by further searches toward stationary points of lower indices and local minimizers.
%Local downward searches are also started from an additional index-$3$ saddle point obtained in a previous computation.

%The displayed connections trace the downward search pathways from the index-10 saddle point through stationary points of lower indices to local minimizers.  Owing to space limitations, Figure \ref{fig:example1-landscape} shows only part of this stationary structure. The direct connections from the index-$10$ saddle point to the index-$3$ saddle points therefore do not imply that stationary points of intermediate indices are absent or that the displayed local minimizers are the only ones that can be located by the downward searches.

From Figure \ref{fig:example1-landscape} we can find that the inverse diffraction grating problem involves multiple local minimizers, illustrating the  nonconvexity of the model.
Such complicated structures indicate that a local iterative method applied directly to the objective functional considered here may converge to an undesired local minimizer without revealing the competing candidates.
In contrast,
the  landscape method employs the information of high-index saddle points to systematically locate multiple local minimizers,
thereby providing a collection of candidates for comparison.
Among located local minimizers,
only one has an objective value that is distinctly smaller than those of the others.
Accordingly,
this local minimizer is selected for grating reconstruction based on its objective value, and an a posteriori comparison shows that the corresponding profile is also the closest to the exact grating profile among the displayed local minimizers. These observations substantiate the effectiveness of the landscape method.
%This observation leads to the further question of whether objective value comparisons remain reliable when several minimizers have nearly minimal objective values. Section \ref{sec5} investigates this question.

\subsection{Comparison with benchmark solver}
We compare the proposed landscape method with the gradient descent method from random initial profiles, a benchmark method for reconstruction in inverse problems
(cf.~\cite{ElserV2018SIIMS,GonzalezM2022SIIMS,LoP2026SIMODS}).
The exact profile is selected as
\begin{equation}\label{idg:eq:benchmark-profile}
f(x)=1.62\cos x+0.25\sin(2x)
-0.35\cos(3x-\pi/6)+0.55\cos(5x),
 \, x\in[0,2\pi].
\end{equation}
% This profile is chosen to include both large-scale and small-scale variations.
Since \eqref{idg:eq:benchmark-profile} can be represented exactly by the Fourier expansion~\eqref{finite-profile} at least with $N=5$, we select $N=5$ and set the wavenumber as $\kappa=5.5$. The noise level is $\delta=0.02$.

For the benchmark test,
we independently generate $4000$ random initial grating profiles,
each lying strictly below the measurement boundary.
The details of the generation procedure are given in Appendix~\ref{idg:app:random-initial-profiles}, which ensures the randomness of the generation under the measurement height $\mathcal H=2.1$.
Starting from each initial profile,
we apply the gradient descent method to the objective functional~\eqref{finite-objective} to optimize the Fourier coefficients $\{c_n\}_{n=0}^{10}$.
The same noisy data vector $\bU^\delta$ is used for all runs.
The step size is initialized at $10^{-4}$ and subsequently updated using the BB2 strategy.
To prevent the grating profile from exceeding the measurement boundary due to an excessively large step size,
we successively halve the step size by backtracking until the profile lies strictly below the measurement boundary.
The gradient descent method is considered to have converged if $\|\nabla J_5(\bC)\|<10^{-2}$.
For a converged run,
we consider the reconstruction successful if the reconstruction error defined in~\eqref{idg:eq:reconstruction-error} satisfies $\mathrm{Err}(f_5)\leqslant0.01$.
Each run is terminated when the gradient convergence criterion is satisfied or when the coefficient vector remains unchanged at machine precision after backtracking.
For comparison,
we also construct the inverse diffraction grating landscape using the proposed landscape method with the same noisy observed data.
Starting from an index-$10$ saddle point,
we locate multiple local minimizers through downward searches.

\begin{figure}[!htbp]
\centering
\includegraphics[width=0.7\textwidth]{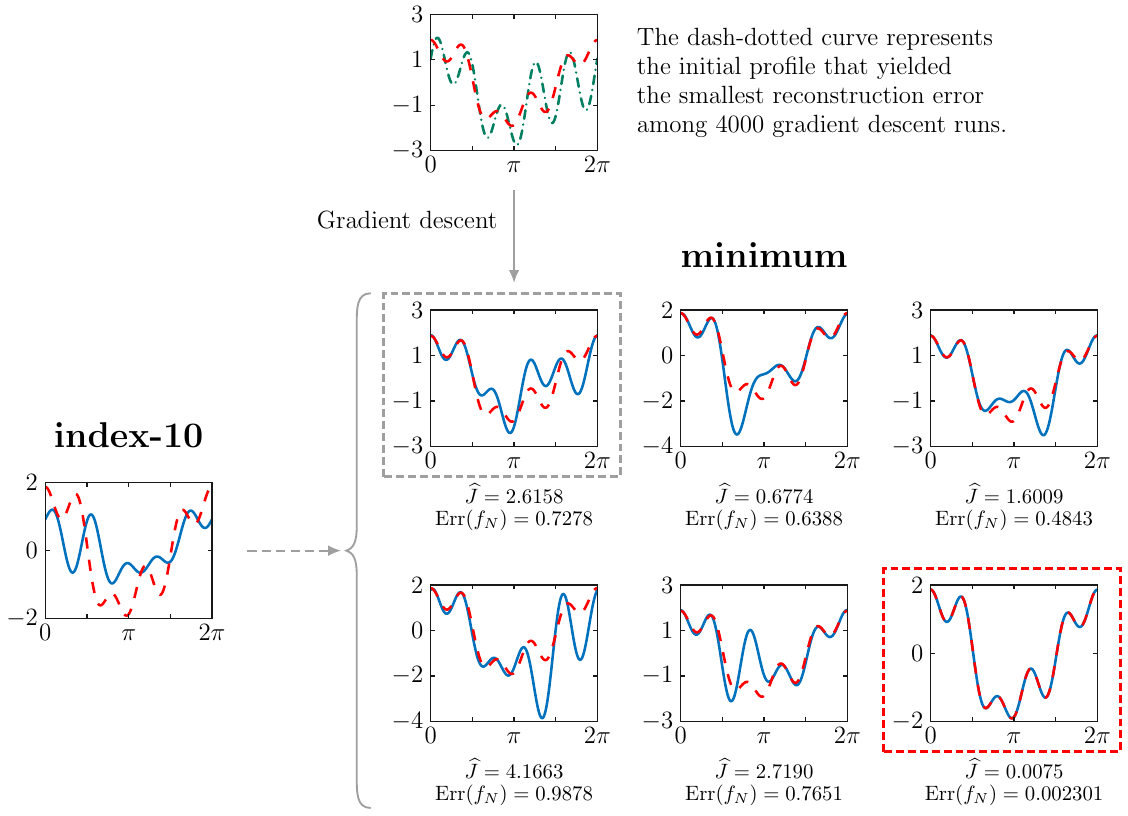}
\caption{Inverse diffraction grating landscape and gradient descent reconstruction for profile~\eqref{idg:eq:benchmark-profile} (exact profiles in dashed red, initial and reconstructed profiles in solid blue).}
\label{idg:fig:benchmark-landscape}
\end{figure}

{\it Comparison of numerical results.} Due to space limitations,
Figure~\ref{idg:fig:benchmark-landscape} shows only a portion of the resulting inverse diffraction grating landscape,
together with the best reconstruction obtained by the gradient descent method. We reach the following observations and conclusions:
\begin{itemize}
\item Among $4000$ gradient descent  tests,
none yields a reconstruction of profile~\eqref{idg:eq:benchmark-profile} with the prescribed accuracy,
and the best reconstruction, shown in the gray dashed box in Figure~\ref{idg:fig:benchmark-landscape},
has a reconstruction error of $0.7278$. We identified this run by comparing the reconstructions with the exact profile after the computations.
We can find that although the corresponding initial profile shown at the top of the figure is relatively close to the exact one, the computed local minimizer by the gradient descent solver still differs substantially from the exact profile.
These observations indicate that the
gradient descent method from random initial profiles may fail to yield an accurate reconstruction, and an accurate reconstruction may require an initial profile sufficiently close to the exact one, which is difficult to be obtained from random generation. 

\item In contrast, 
the landscape method systematically locates multiple local minimizers, and the one enclosed in the red dashed box in Figure~\ref{idg:fig:benchmark-landscape}
has an objective value distinctly smaller than those of the others and is therefore selected for reconstruction.
The corresponding reconstruction error is $0.002301$,
which is substantially smaller than the minimum error $0.7278$ obtained from  $4000$ gradient descent tests. The key of such improvement lies in the employment of the information of high-index saddle points, which provide efficient search directions for FHiSD.
These results  suggest the potential of the landscape method for reconstructing the relatively complex profile considered here.
\end{itemize}

%%%%%%%%%%%%%%%%%%%%%%%%%%%%%%%%%%%%%%%%%%%%%%%%%%%%%%%
%%%%%%%%%%%%%%%%%%%%%%%%%%%%%%%%%%%%%%%%%%%%%%%%%%%%%%%
\section{Analysis of inverse diffraction grating landscape}
\label{sec5}
This section examines the reliability of objective values for grating reconstruction and the influence of noise,
Tikhonov regularization,
and the incident angle.
To examine how these factors affect the complexity of the solution landscapes and thus the effectiveness of the profile recovery,
the parameters are selected such that the sizes of the solution landscapes are moderate and can be displayed in details.

\subsection{Reliability of objective values}
The objective value provides a natural measure of the agreement between the calculated and observed scattering data.
However, due to the nonconvexity of the inverse problem, it is theoretically possible that there exist multiple minimizers with nearly minimal objective values but markedly different grating profiles.
In such cases,
the objective values alone may not be sufficient to identify the appropriate reconstruction.
%We therefore examine the relation between objective values and reconstruction accuracy by comparing local minimizers and their corresponding profiles at different wavenumbers.

\begin{figure}[!htbp]
\centering
\includegraphics[width=\textwidth]{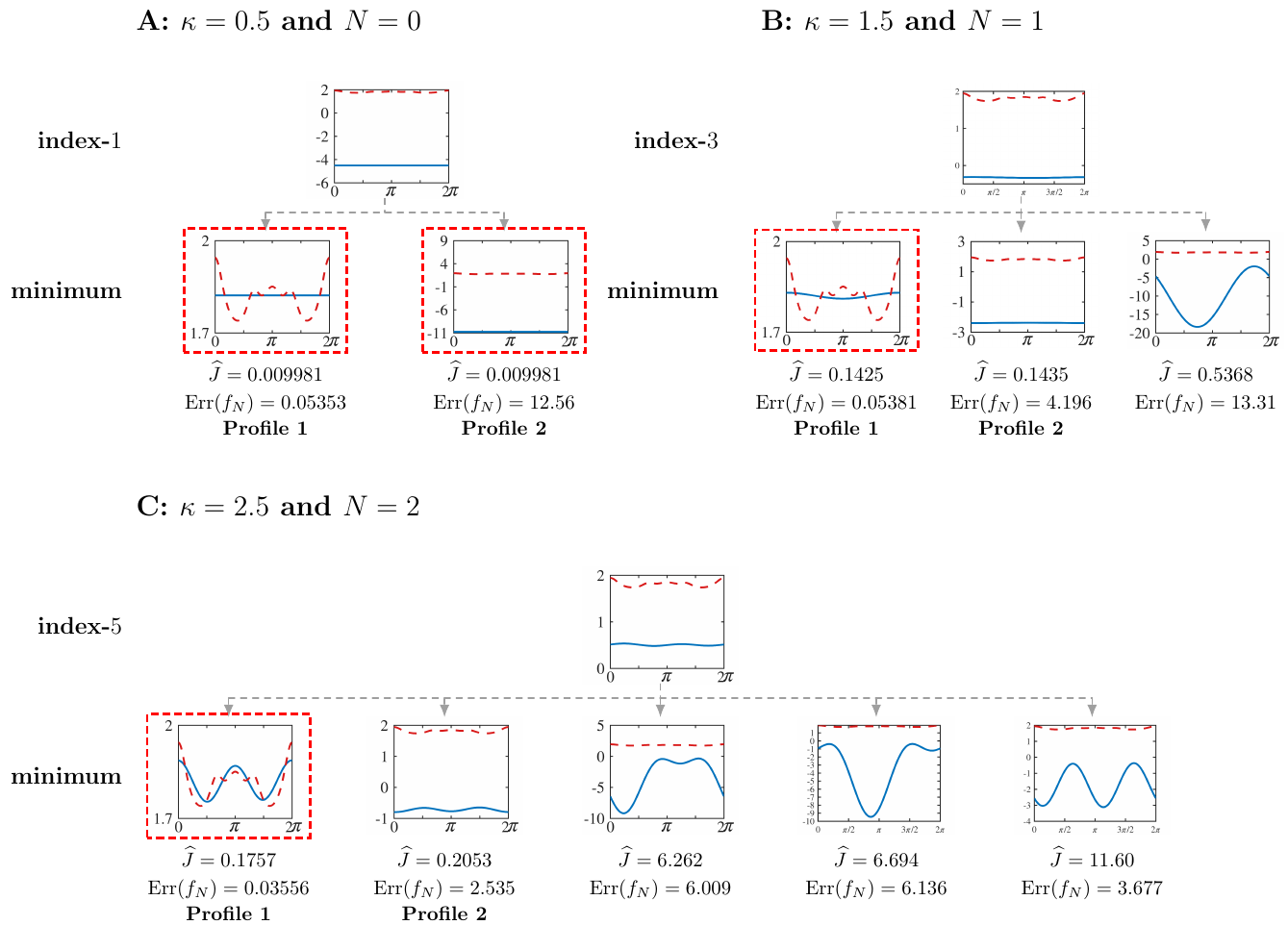}
\caption{Inverse diffraction grating landscapes for profile~\eqref{idg:eq:wavenumber-profile}  (exact profiles in dashed red, reconstructed profiles in solid blue).}
\label{idg:fig:partial-wavenumber-landscapes}
\end{figure}

We employ the proposed landscape method to demonstrate this issue since the landscape method is capable of locating multiple local minimizers for examination. We consider an exact grating profile given by
\begin{align}\label{idg:eq:wavenumber-profile}
f(x)=1.7+0.05e^{\cos 2x}+0.04e^{\cos 3x},
\qquad x\in[0,2\pi].
\end{align}
The measurement height is $\mathcal H=2.1$,
and the noise level is $\delta=0.02$.
The landscapes are constructed separately at $\kappa=0.5,1.5,2.5$ using $N=0,1,2$,
respectively (cf. Cases A--C in Figure \ref{idg:fig:partial-wavenumber-landscapes}). According to the Heisenberg uncertainty principle (cf.~\cite{BaoG2015IP}),
features much smaller than half a wavelength are difficult to resolve,
and shorter wavelengths may therefore resolve finer details of the grating profile,
so we increase the Fourier truncation order with the wavenumber to represent these details in the reconstruction.
%For each wavenumber, the candidate profiles are evaluated using the same noisy observation data.

For conciseness,
only part of the saddle points in the landscapes at Cases B--C are displayed.
For each wavenumber,
the two corresponding local minimizers with the lowest objective values are shown in Figure~\ref{idg:fig:partial-wavenumber-landscapes},
together with their reconstruction errors.
The following observations and conclusions can be reached:

~\\
\textit{Reliability examination of objective values.} %\textbf{Similar objective values can correspond to markedly different reconstruction errors.}
For Case A,
there exist two local minimizers corresponding to constant grating profiles.
Their objective values are nearly equal,
whereas their reconstruction errors differ markedly.
Specifically, Profile 1 provides a much better constant approximation to the exact grating,
while Profile 2 is far from it.
This phenomenon is consistent with the nonuniqueness result for flat gratings under a single incident plane wave.
For instance, distinct parallel flat gratings can generate the same total field above the grating when their relative positions satisfy the corresponding phase relation (cf.~\mbox{\cite[proof of Theorem~1]{ElschnerHu2010IP}}).
For a flat grating $f(x)=c_0<\mathcal H$,
as in the cited proof,
the incident wave and its Dirichlet reflection give $u_{c_0}(x,\mathcal H)=e^{i\alpha x}\big(e^{-i\beta\mathcal H}-e^{i\beta\mathcal H-2i\beta c_0}\big)$.
Since $c_0$ appears only in the phase factor $e^{-2i\beta c_0}$, the measured total field and hence the objective value are periodic in the grating height with period $\Delta c_0=\pi/\beta$.
In Case A, $\kappa=0.5$ and $\theta=-\pi/3$, giving $\Delta c_0=\pi/(\kappa\cos\theta)=4\pi\approx12.57$. 
Profiles 1 and 2 differ in height by approximately one period, which explains why their objective values are nearly equal.
Therefore,
for constant gratings,
nearly minimal objective values may correspond to substantially different profiles,
and the objective value alone may be insufficient to identify the profile closer to the exact grating.

For Case B,
the two local minimizers with the lowest objective values remain close in objective value,
whereas their reconstructed profiles and reconstruction errors differ substantially.
Unlike the two candidates at Case A,
these reconstructed profiles are nonconstant,
showing that the ambiguity is not restricted to constant grating profiles.
For Case C,
the two lowest objective values are clearly separated.
The local minimizer with the smaller objective value also has the smaller reconstruction error.
These observations suggest that measurements at a higher wavenumber may help to distinguish competing reconstruction candidates. 

Furthermore, it is proved in, e.g. \cite{HettlichF2002IP}, that two profiles lying within a band of width smaller than $\pi/\kappa$ coincide if they can generate the same observed data, which indicates the unique determination of the inverse diffraction grating problem. In particular, two distinct flat gratings generating the same observed data must differ in height by at least $\pi/\kappa$. Though the local minimizers in the landscapes may not generate the observed data exactly, we observe in  Figure \ref{idg:fig:partial-wavenumber-landscapes} that the two constant profiles in Case A have nearly equal objective values and differ in height by more than $\pi/\kappa$. These observations provide inspirations for further theoretical studies of the inverse diffraction grating problem.

~\\
\textit{Role of physical constraints.}
In practical grating configurations,
known substrate and fabrication structures can provide geometric information for restricting admissible designs.
For example,
the dielectric grating in \cite{ClausnitzerT2005OE} is described relative to an interface between the grating and the substrate,
while \cite{ProbstM2024OE} incorporates geometric constraints arising from fabrication requirements to exclude unsupported configurations in grating couplers.
To illustrate how such information would affect the present example,
we consider the geometric setting in \cite{BaoG2012JOSAA},
where the grating is assumed to lie above the $x$ axis.
With this prescribed position condition,
the grating profiles corresponding to the candidate local minimizers shown in Figure \ref{idg:fig:partial-wavenumber-landscapes} should satisfy $0<f_N(x)<\mathcal H$ for $0\leqslant x\leqslant2\pi$.
Although this condition was not imposed in the present landscape computation,
evaluating the reconstructed profiles over the whole period shows that Profile 1 satisfies the condition at all three wavenumbers,
whereas Profile 2 lies below the reference plane throughout the period.
For Cases A--B,
this geometric condition excludes Profile 2 and leaves Profile 1 as the unique reconstruction candidate.
% In Case A,
% $\mathcal H<\pi/\kappa$ also ensures that two profiles satisfying this condition must coincide if they produce the same exact continuous scattering data for the same incident plane wave,
% by \cite[Theorem~2.1]{HettlichF2002IP}.
For Case C,
Profile 1 has already been selected based on its lower objective value.
The reconstruction errors in Figure~\ref{idg:fig:partial-wavenumber-landscapes} provide an a posteriori verification that Profile 1 is more accurate in all three cases. These observations indicate that a combination of physical constraints and the examination of objective values would lead to a more accurate reconstruction.
%The excluded candidates nevertheless remain local minimizers of the original objective functional.

%%%%%%%%%%%%%%%%%%%%%%%%%%%%%%%%%%%%%%%%%%%%%%%%%%%%%%%
%%%%%%%%%%%%%%%%%%%%%%%%%%%%%%%%%%%%%%%%%%%%%%%%%%%%%%%
\subsection{Impact of noise and Tikhonov regularization}
% \label{sec6}
In practical reconstruction,
the observed data are inevitably affected by noise,
and the stationary structure of the resulting objective functional may change under data perturbations. Furthermore,
regularization is often incorporated into optimization-based reconstruction methods.
This motivates us to examine how noise and Tikhonov regularization affect the structure of the solution space of the inverse diffraction grating problem.
Following the Tikhonov regularization used for grating profile reconstruction in
\cite{BrucknerG2003PIA,ZhangR2015JCP},
for the noisy observation data $\bU^\delta$ we consider the regularized objective functional
\begin{align*}
J_{N,\mu}^{\delta}(\bC)
:=
\frac12\|\bF(\bC)-\bU^\delta\|_2^2
+\frac{\mu}{2}\|f_N\|_{L^2(0,2\pi)}^2,
\qquad \mu\geqslant0,
\end{align*}
where $\mu$ is the regularization parameter.
For each fixed noise level,
$J_{N,0}^{\delta}$ is the unregularized objective functional associated with the noisy data $\bU^\delta$.%,whereas $\mu>0$ introduces the $L^2$ regularization term.

\begin{figure}[!t]
\centering
\includegraphics[width=0.92\textwidth]{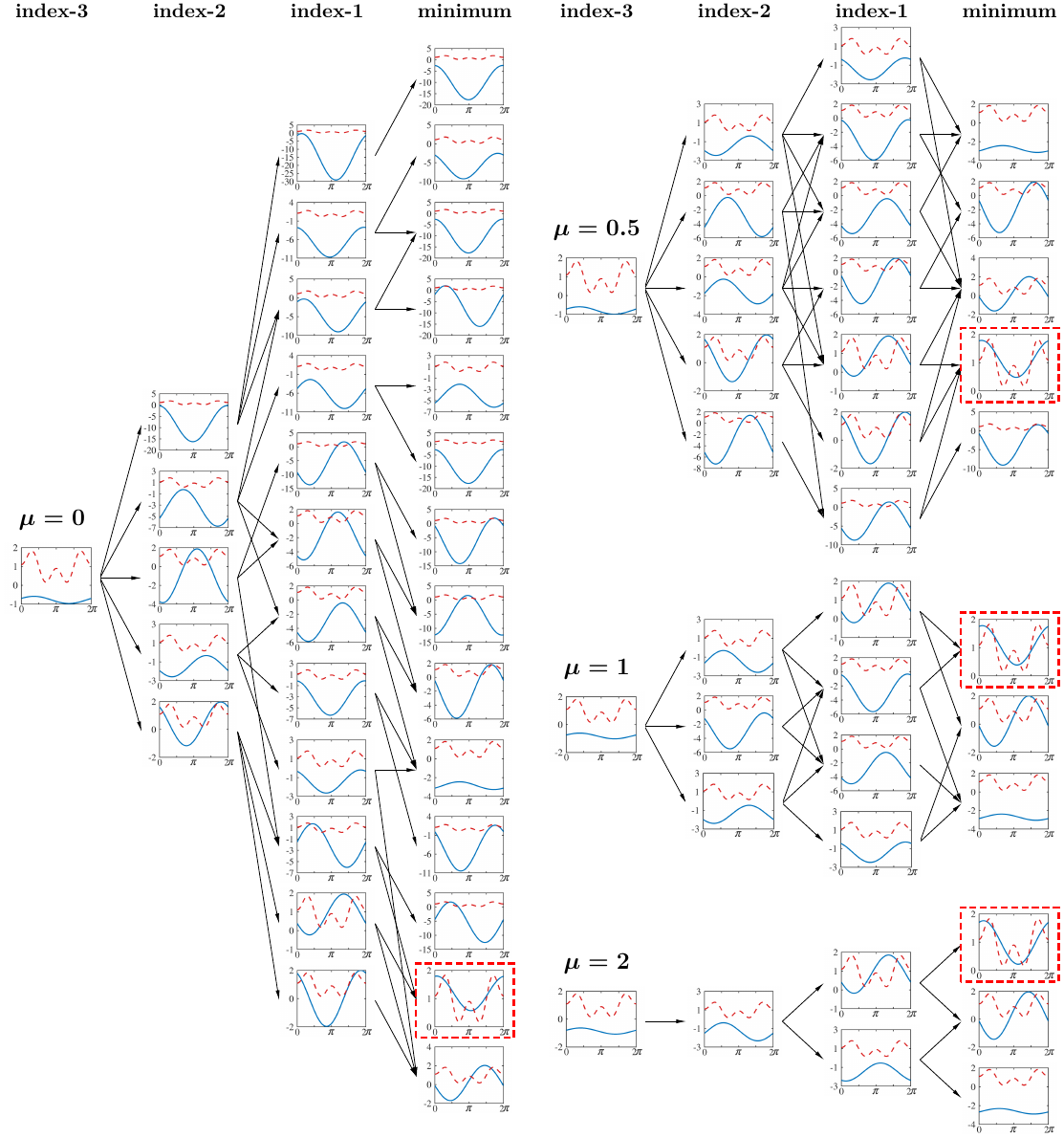}
\caption{Inverse diffraction grating landscapes for profile~\eqref{idg:eq:example2-profile} with different regularization parameters at noise level $\delta=0.02$ (exact profiles in dashed red, reconstructed profiles in solid blue).}
\label{fig:regularized-landscapes}
\end{figure}

\begin{figure}[!t]
\centering
\includegraphics[width=0.92\textwidth]{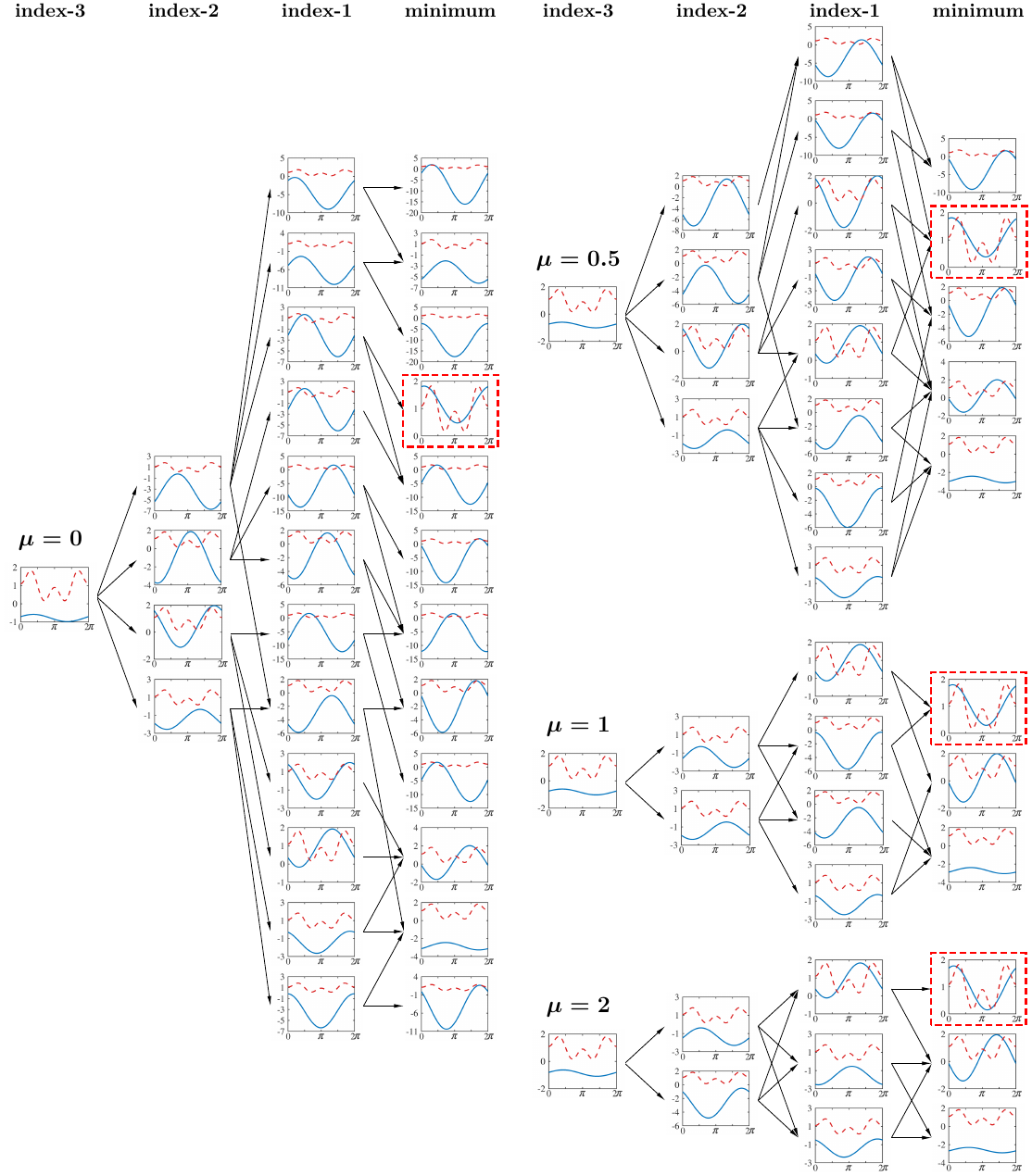}
\caption{Inverse diffraction grating landscapes for profile~\eqref{idg:eq:example2-profile} with different regularization parameters at noise level $\delta=0.5$ (exact profiles in dashed red, reconstructed profiles in solid blue).}
\label{fig:regularized-landscapes-b}
\end{figure}

\begin{figure}[!htbp]
\centering
\includegraphics[width=0.92\textwidth]{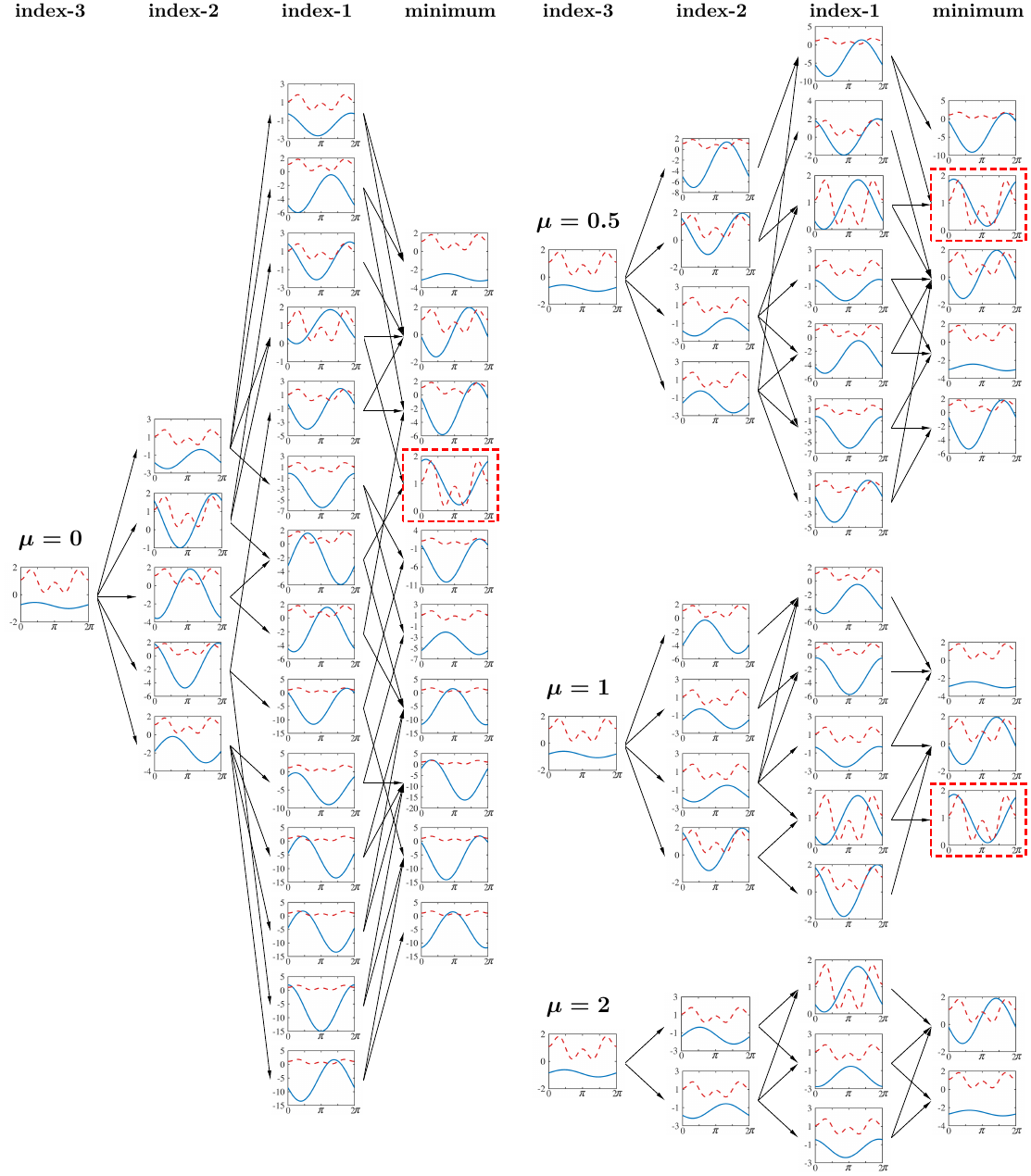}

\caption{Inverse diffraction grating landscapes for profile~\eqref{idg:eq:example2-profile} with different regularization parameters at noise level $\delta=2$ (exact profiles in dashed red, reconstructed profiles in solid blue).}
\label{fig:regularized-landscapes-c}
\end{figure}

For the numerical comparison,
we consider the grating profile
\begin{align}\label{idg:eq:example2-profile}
f(x)=1+0.6\cos x-0.5\cos(3x),
\qquad x\in[0,2\pi],
\end{align}
and fix the wavenumber at $\kappa=1.5$ with
$N=1$.
Three noise levels,
$\delta=0.02$, $0.5$, and $2$,
are considered.
Figures \ref{fig:regularized-landscapes},
\ref{fig:regularized-landscapes-b},
and \ref{fig:regularized-landscapes-c} present the corresponding inverse diffraction grating landscapes for $\delta=0.02$, $0.5$, and $2$, respectively.
Each figure contains the landscapes for $\mu=0$, $0.5$, $1$, and $2$.
For each fixed $\delta$,
the same noisy data vector is used for all values of $\mu$.
%The same realization of the random variables is used at all noise levels, with only the perturbation amplitude changed through $\delta$.
 The computed stationary points are required to satisfy $\|\nabla J_{N,\mu}^{\delta}(\bC)\|<10^{-2}$.

Based on these landscapes, the following investigations and conclusions can be obtained:

~\\
\textit{Landscape simplification by regularization.} %\textbf{The displayed landscapes generally become simpler as $\mu$ increases.}
For each fixed noise level,
fewer saddle points are generally located as $\mu$ increases.
This observation can be interpreted from the Hessian of the regularized objective functional,
which is given by
\begin{align*}%\label{idg:eq:regularized-hessian}
H_{N,\mu}^{\delta}(\bC)
=
H_N^{\delta}(\bC)+\mu\pi D,
\quad
D=\operatorname{diag}(2,1,\ldots,1),
\end{align*}
where $H_N^{\delta}(\bC)$ denotes the Hessian of the unregularized objective functional associated with the noisy data $\bU^\delta$.
Since $D$ is positive definite,
for each fixed $\bC$ the ordered eigenvalues of $H_{N,\mu}^{\delta}(\bC)$ are nondecreasing with respect to $\mu$.
Consequently,
the number of negative eigenvalues at a fixed point cannot increase as $\mu$ increases.
Since the index of a stationary point is determined by the number of negative eigenvalues of its Hessian,
this change in the Hessian eigenvalues is consistent with the observed changes in the indices of saddle points and the simpler stationary structure in these figures. Thus, an application of the regularization may lead to a simplification of the solution space of the inverse diffraction grating problem.

%Thus, in the landscape framework, the regularization parameter not only modifies the objective functional, but may also influence the Hessian eigenvalues and thereby affect the indices of its stationary points.

~\\
\textit{Appropriate regularization reduces the effect of noise.} %\textbf{The computed landscapes suggest reduced sensitivity to data perturbations under regularization.}
When $\mu=0$,
the landscape varies irregularly as $\delta$ changes,
with saddle points appearing or disappearing without a clear monotone tendency.
Such behavior is consistent with the fact that the influence of perturbations in $\bU^\delta$ on the stationary structure of the resulting objective functional is difficult to predict directly.
As $\mu$ increases,
the landscapes corresponding to different noise levels exhibit smaller variations in their stationary structures, which may be favorable for the profile reconstruction.

\begingroup
\raggedbottom
\setlength{\intextsep}{6pt}

\begin{table}[!htbp]
\centering
\caption{Minimum reconstruction errors for profile~\eqref{idg:eq:example2-profile} with different regularization parameters and noise levels.}
\label{idg:tab:regularization-min-errors}
\begingroup
\renewcommand{\arraystretch}{1.3}
\setlength{\tabcolsep}{20pt}
\begin{tabular}{@{}ccccc@{}}
\toprule
\multirow{2}{*}{$\delta$}
& \multicolumn{4}{c}{$\mathrm{Err}(f_N)$}\\
\cmidrule(lr){2-5}
& $\mu=0$ & $\mu=0.5$ & $\mu=1$ & $\mu=2$\\
\midrule
$0.02$ & $0.4057$ & $0.3937$ & $0.3935$ & $0.4212$ \\
$0.5$ & $0.4031$ & $0.4023$ & $0.4117$ & $0.4489$ \\
$2$ & $0.4449$ & $0.4612$ & $0.4803$ & $1.5812$ \\
\bottomrule
\end{tabular}
\endgroup
\end{table}

~\\
\textit{Interaction between regularization and noise.}
In Table~\ref{idg:tab:regularization-min-errors} we collect the smallest reconstruction errors among the profiles corresponding to the computed local minimizers shown in Figures \ref{fig:regularized-landscapes}--\ref{fig:regularized-landscapes-c} at different noise levels $\delta$ and regularization parameters $\mu$. These minimum errors are computed after reconstruction using the exact profile. They do not provide a rule for selecting a candidate or choosing $\mu$ from the measurements alone.
We can observe that for small $\delta$ (i.e. the small noise), the minimum reconstruction error only varies slightly over different values of $\mu$ (i.e. different degree of regularization).
At $\delta=0.5$, the minimum reconstruction error decreases slightly from 0.4031 to 0.4023 and then increases to 0.4489 as $\mu$ increases from 0 to 2. At $\delta=2$,
the minimum reconstruction error increases with each increment of $\mu$.
We also observe that even at the lowest noise level $\delta=0.02$, the minimum reconstruction errors range from 0.3935 to 0.4212.
This can be largely attributed to the Fourier truncation error.
For $N=1$, the missing term $-0.5\cos(3x)$ in \eqref{idg:eq:example2-profile} gives a Fourier truncation error of $\left(\frac{1}{2\pi}\int_0^{2\pi}0.5^2\cos^2(3x)\td x\right)^{1/2}=0.5/\sqrt{2}\approx0.3536$, which provides a lower bound on the error \eqref{idg:eq:reconstruction-error}.
These results suggest that  for the case of small noise, the regularization can be applied to simplify the structures of the solution space without substantial effects on the reconstruction accuracy, which provides a justification for the wide application of the regularization. Instead, for the case of large noise,  a relatively large regularization parameter may degrade reconstruction accuracy, indicating that it is not always appropriate to impose strong regularization.

\endgroup

\begingroup\raggedbottom
\setlength{\textfloatsep}{12pt}
\setlength{\intextsep}{4pt}

\subsection{Impact of incident angle}
In this subsection, we examine the impact of the incident angle on grating reconstruction, based on profiles with different complexities. Here the complexity of the profile is characterized by the truncation error of its Fourier approximation.
To fully display the solution landscapes, we set a relatively low wavenumber $\kappa=1.5$ and  Fourier truncation order  $N=1$ (i.e. the Fourier approximation space is $\operatorname{span}\{1,\sin x,\cos x\}$).
We consider the following profile
\begin{align}\label{idg:eq:incident-angle-profile}
f_\lambda(x)=1+b_1\sin x
+\lambda\bigl[0.8\sin(x+1.2\sin x)-b_1\sin x\bigr],
\end{align}
where $\lambda\geqslant 0$ and $b_1=\frac{1}{\pi}\int_0^{2\pi}\bigl[1+0.8\sin(t+1.2\sin t)\bigr]\sin t\,\mathrm{d}t$.
The best $L^2$ approximation of $f_\lambda$ in $\operatorname{span}\{1,\sin x,\cos x\}$ is $1+b_1\sin x$, with
the corresponding Fourier truncation error 
\begin{align}\label{idg:eq:fourier-truncation-error}
\bigl\|f_\lambda-(1+b_1\sin x)\bigr\|_{L^2(0,2\pi)}
=\lambda\bigl\|0.8\sin(x+1.2\sin x)-b_1\sin x\bigr\|_{L^2(0,2\pi)}.
\end{align}
Thus the truncation error grows with an increment of $\lambda$. Furthermore,
due to the orthogonality between $f_\lambda-(1+b_1\sin x)$ and the Fourier approximation space, the reconstruction error \eqref{idg:eq:reconstruction-error} can be decomposed as
\begin{align}\label{idg:eq:incident-angle-error-decomposition}
\mathrm{Err}(f_N)^2
=\frac{1}{2\pi}\bigl\|f_\lambda-(1+b_1\sin x)\bigr\|_{L^2(0,2\pi)}^2
+\frac{1}{2\pi}\bigl\|f_N-(1+b_1\sin x)\bigr\|_{L^2(0,2\pi)}^2,
\end{align}
the second right-hand term of which refers to the square of the reconstruction error to the best approximation. Such decomposition admits us to perform a more subtle quantitative analysis for the reconstruction errors.

We set $\delta=0$ to compare the reconstructions without added measurement noise.
Figures~\ref{idg:fig:incident-angle-landscapes}--\ref{idg:fig:incident-angle-landscapes-c} present the inverse diffraction grating landscapes for $\lambda=0,0.5,1$,
respectively.
Each figure contains the landscapes constructed separately at $\theta=-\pi/3,-\pi/6,0$.
Furthermore, for each $\lambda$ and each incident angle,
Table~\ref{idg:tab:incident-angle-min-errors} gives the minimum reconstruction errors to the best approximation over the displayed local minimizers.
%By excluding the Fourier truncation error in~\eqref{idg:eq:fourier-truncation-error}, we can see more clearly how this minimum distance varies with the complexity of the exact profile at a fixed incident angle.

\begin{table}[!htbp]
\centering

\caption{Minimum reconstruction errors to the best approximation over the displayed local minimizers for different incident angles and exact profiles~\eqref{idg:eq:incident-angle-profile}.}
\label{idg:tab:incident-angle-min-errors}
\begingroup
\renewcommand{\arraystretch}{1.3}
\setlength{\tabcolsep}{16pt}
\begin{tabular}{cccc}
\toprule
$\lambda$ & $\theta=-\pi/3$ & $\theta=-\pi/6$ & $\theta=0$\\
\midrule
$0$   & $0.0000$ & $0.0000$ & $0.0000$\\
$0.5$ & $0.1099$ & $0.0865$ & $0.0603$\\
$1$   & $0.2945$ & $0.2327$ & $0.1692$\\
\bottomrule
\end{tabular}
\endgroup
\end{table}
\begin{figure}[H]
\centering\setlength{\abovecaptionskip}{6pt}\setlength{\belowcaptionskip}{0pt}
\includegraphics[width=\textwidth]{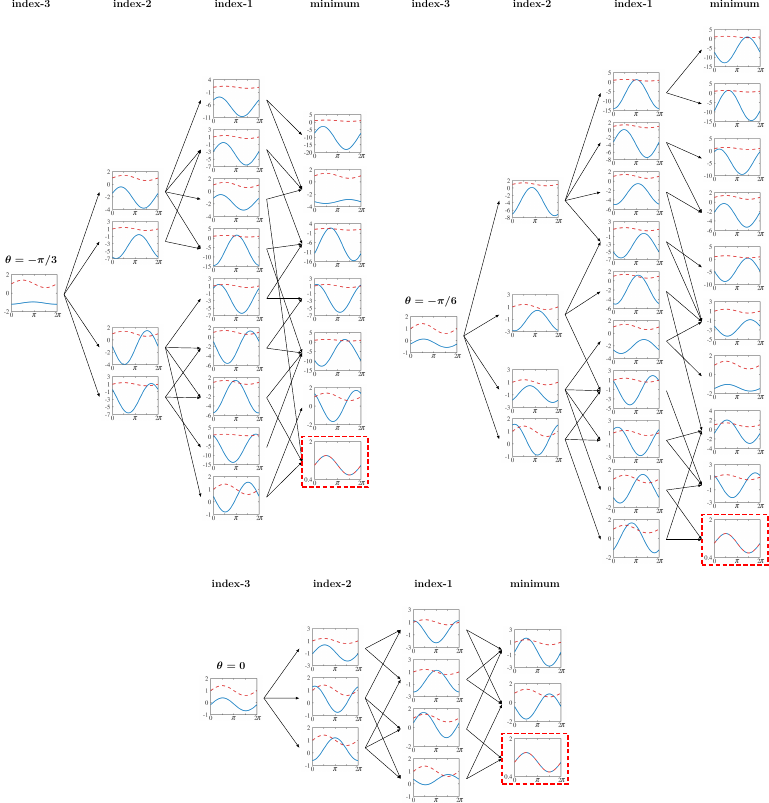}
\caption{Inverse diffraction grating landscapes for profile~\eqref{idg:eq:incident-angle-profile} with  $\lambda=0$ (exact profiles in dashed red, reconstructed profiles in solid blue).}
\label{idg:fig:incident-angle-landscapes}
\end{figure}
From Figures~\ref{idg:fig:incident-angle-landscapes}--\ref{idg:fig:incident-angle-landscapes-c} we can find that the landscapes under $\theta=0$ are much simpler than those under $\theta=-\pi/3$ and $\theta=-\pi/6$. Also,
 Table \ref{idg:tab:incident-angle-min-errors} indicates that even when the Fourier truncation error is excluded,
the minimum reconstruction error to the best approximation at each fixed incident angle still increases with the complexity of the profile (i.e. the value of $\lambda$).
For $\lambda=0.5$ and $1$,
the minimum reconstruction error to the best approximation decreases with an increment of the incident angle. For $\lambda=0$, the minimum error is zero to four decimal places at all three angles.
%For the simple profile, the best approximation coincides with the exact profile and can be recovered at each incident angle to the precision shown in the table.

These results suggest that for a given profile, the  data under different incident angles may lead to reconstructions with different accuracies, and there may exist a specific incident angle (e.g. $\theta=0$ in our experiments) that corresponds to a simple landscape and a good reconstruction. Thus, the choice of incident angle deserves particular attention when designing single-angle measurements.
\begin{figure}[!t]
\centering

\includegraphics[width=\textwidth]{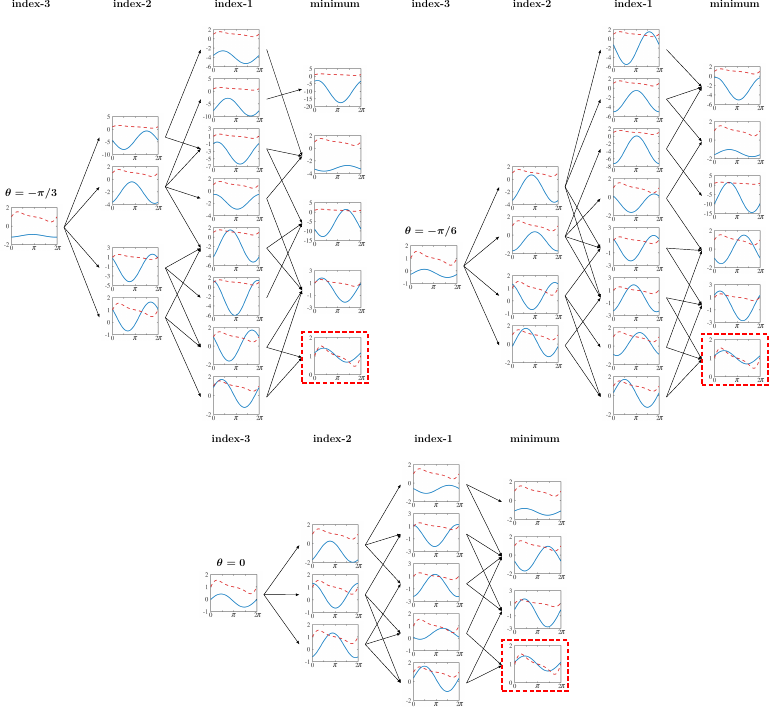}
\caption{Inverse diffraction grating landscapes for profile~\eqref{idg:eq:incident-angle-profile} with  $\lambda=0.5$ (exact profiles in dashed red, reconstructed profiles in solid blue).}
\label{idg:fig:incident-angle-landscapes-b}
\end{figure}
\begin{figure}[!t]
\centering

\includegraphics[width=\textwidth]{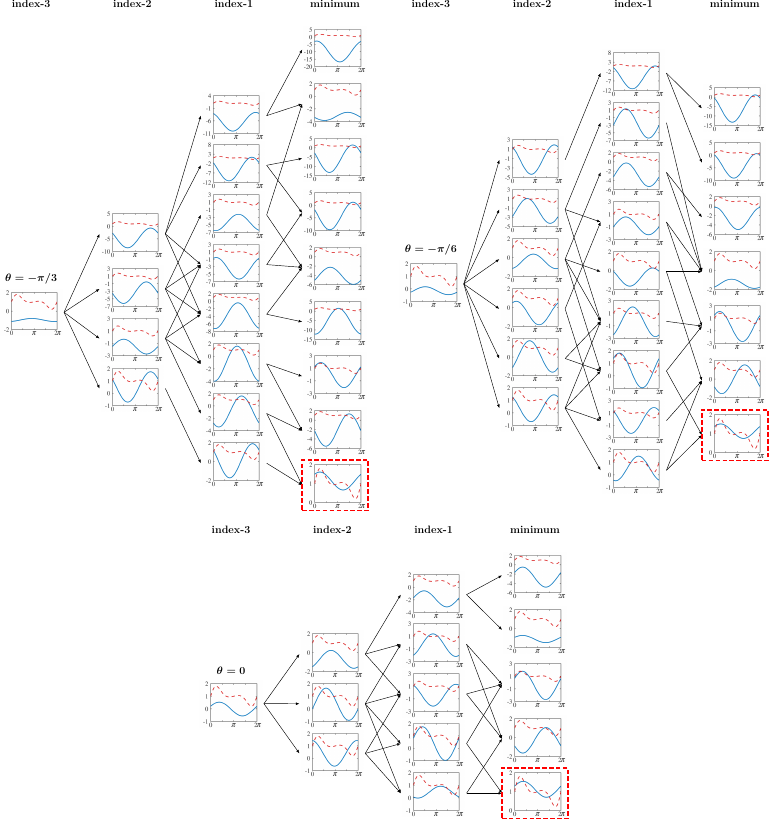}
\caption{Inverse diffraction grating landscapes for profile~\eqref{idg:eq:incident-angle-profile} with  $\lambda=1$ (exact profiles in dashed red, reconstructed profiles in solid blue).}
\label{idg:fig:incident-angle-landscapes-c}
\end{figure}

\par

\section{Concluding remarks}\label{sec6}

\begingroup
\widowpenalties 5 10000 10000 10000 10000 0\relax
\emergencystretch=2em
In this paper,
we propose a landscape algorithm for the inverse diffraction grating problem.
Using derivatives of the objective functional,
we formulate the FHiSD for the inverse diffraction grating problem.
With a Fourier parametrization,
the numerical FHiSD is used to construct inverse diffraction grating landscapes,
in which stationary points and their connections are organized into a pathway map.
 The numerical results indicate that the profile can be properly reconstructed using only the observation data at a single wavenumber and a single incident angle,
with less dependence on good initial guesses.
The benchmark test further suggests that the landscape method may locate appropriate local minimizers
that are difficult to reach by gradient descent from random initial profiles.
Numerical experiments not only demonstrate the effectiveness of the landscape method in reconstructing the grating profile, but also provide a comprehensive investigation of
the reliability of objective values and the impacts of  noise,
Tikhonov regularization,
and incident angle.
Based on the current work, several aspects of the proposed method deserve further investigation,
including its theoretical analysis and extension to a broader class of non-convex inverse problems.
\par
\endgroup

\begin{samepage}
\textbf{Disclosure on AI Use.}
The authors used OpenAI's ChatGPT to discuss the numerical comparisons and check mathematical arguments, and Codex to organize existing numerical results and assemble figures.
The authors assume responsibility for all content.
\par\end{samepage}

%%%%%%%%%%%%%%%%%%%%%%%%%%%%%%%%%%%%%%%%%%%%%%%%%%%%%%%
%%%%%%%%%%%%%%%%%%%%%%%%%%%%%%%%%%%%%%%%%%%%%%%%%%%%%%%
\appendix
\section{Details of the generation of random initial grating profiles}
\label{idg:app:random-initial-profiles}

\textit{A general procedure.} The initial profile takes the following form
\begin{align*}
f_5(x)
&=c_0+\rho(\mathcal H-c_0)
\frac{\displaystyle\sum_{n=1}^{5}
\bigl(c_{2n-1}\cos(nx)+c_{2n}\sin(nx)\bigr)}
{\displaystyle\max_{0\leqslant t\leqslant2\pi}
\sum_{n=1}^{5}
\bigl(c_{2n-1}\cos(nt)+c_{2n}\sin(nt)\bigr)}.
\end{align*}
Here we sample the initial mean height $c_0$ uniformly from $[-2,\mathcal H)$.
We draw the remaining ten Fourier coefficients
$c_{2n-1}$ and $c_{2n}$ $(1\leqslant n\leqslant5)$
from the standard normal distribution,
independently of one another and of $c_0$.
We also sample the scaling parameter $\rho$ uniformly from $(0,1)$,
independently of all $11$ Fourier coefficients.

\textit{Explanation of sampling criteria.}
We first explain why $c_0$ is sampled uniformly from $[-2,\mathcal H)$
and then show how the standard normal distribution is used
to treat all five Fourier modes equally and to sample their phases uniformly.
Since the minimum of \eqref{idg:eq:benchmark-profile}
is approximately $-1.9084$,
we choose $-2$ as the lower bound for $c_0$.
We sample $c_0$ uniformly to avoid favoring any value in the prescribed range.
For $1\leqslant n\leqslant5$,
the two terms $c_{2n-1}\cos(nx)$ and $c_{2n}\sin(nx)$
in~\eqref{finite-profile} have the same frequency
and together form the $n$th Fourier mode of the grating profile.
By the cosine difference formula,
their sum can be written as $A_n\cos(nx-\psi_n)$,
where $A_n\geqslant0$ and $\psi_n\in[0,2\pi)$
are the amplitude and phase of the $n$th Fourier mode, respectively.
Comparing the coefficients of $\cos(nx)$ and $\sin(nx)$,
we obtain $c_{2n-1}=A_n\cos\psi_n$ and $c_{2n}=A_n\sin\psi_n$,
and hence $A_n=\sqrt{c_{2n-1}^2+c_{2n}^2}$.
Since the five coefficient pairs are independent and identically distributed,
so are the corresponding amplitudes $A_n$.
Moreover,
since $c_{2n-1}$ and $c_{2n}$ are independent standard normal random variables,
their joint probability density is
$\frac{1}{2\pi}\exp(-(c_{2n-1}^2+c_{2n}^2)/2)
=\frac{1}{2\pi}\exp(-A_n^2/2)$.
For a given amplitude $A_n>0$,
this density is the same for all values of $\psi_n$.
Thus, the five phases $\{\psi_n\}_{n=1}^5$ are independently and uniformly distributed in $[0,2\pi)$.

\textit{Verification of the height constraint.}
To show that the initial grating profile satisfies
$\max_{x\in[0,2\pi]}f_5(x)<\mathcal H$,
we first prove that the denominator in the expression for $f_5(x)$
is strictly positive.
We assume that $c_1,\ldots,c_{10}$ are not all zero.
This assumption excludes only constant initial profiles,
which are completely determined by their mean height
and exhibit no shape variations.
Since
$\int_0^{2\pi}\cos(nt)\,\td t
=\int_0^{2\pi}\sin(nt)\,\td t=0$
for $1\leqslant n\leqslant5$,
we have
\begin{align*}
\int_0^{2\pi}
\sum_{n=1}^{5}
\bigl(c_{2n-1}\cos(nt)+c_{2n}\sin(nt)\bigr)\,\td t=0.
\end{align*}
On the other hand,
by the orthogonality of the trigonometric functions,
we obtain
\begin{align*}
\int_0^{2\pi}
\left[
\sum_{n=1}^{5}
\bigl(c_{2n-1}\cos(nt)+c_{2n}\sin(nt)\bigr)
\right]^2\,\td t
=\pi\sum_{j=1}^{10}c_j^2>0.
\end{align*}
Thus, the trigonometric sum is not identically zero.
Suppose, to the contrary, that the denominator is nonpositive.
Since the denominator is the maximum of the trigonometric sum over $[0,2\pi]$,
the sum is nonpositive throughout this interval.
As the sum is not identically zero, it must be strictly negative at some point.
By continuity,
it is strictly negative on a subinterval of positive length.
Consequently, its integral over $[0,2\pi]$ is strictly negative.
This contradicts the fact that the integral is zero.
Therefore, the denominator is strictly positive.
Since the denominator is the strictly positive maximum of the trigonometric sum,
the fraction in the expression for $f_5(x)$ has a maximum value of $1$.
Moreover, since $c_0<\mathcal H$ and $0<\rho<1$,
the scaling factor satisfies $0<\rho(\mathcal H-c_0)<\mathcal H-c_0$.
Then it follows that
$\max_{x\in[0,2\pi]}f_5(x)=c_0+\rho(\mathcal H-c_0)<\mathcal H$.

\nolinenumbers

\endgroup
\FloatBarrier
\end{document}